\documentclass{amsart}
 \usepackage[sorted-cites]{amsrefs}
\usepackage{amsfonts}
\usepackage{tikz}
\usepackage{float}
\usepackage{graphicx}
\usepackage{amscd}
\usepackage{amsmath}
\usepackage{amssymb}
\usepackage{xcolor}
\usepackage{hyperref}
\hypersetup{hidelinks}

\definecolor{pinchGray}{HTML}{B8B8B8}
\definecolor{pinchYellow}{HTML}{F2D36B}
\definecolor{pinchBlue}{HTML}{CDE5F5}
\definecolor{pinchInk}{HTML}{263746}
\definecolor{pinchGreen}{HTML}{66A866}

\makeatletter
\@namedef{subjclassname@2010}{%
  \textup{2010} Mathematics Subject Classification}
\makeatother

\usepackage{mathrsfs}
\usepackage{amsbsy}

\newtheorem{corollary}{\bf Corollary}

\newtheorem{lemma}{\bf Lemma}

\newtheorem{proposition}{\bf Proposition}
\newtheorem{example}{\bf Example}
\newtheorem{remark}{Remark}

\newtheorem{theorem}{\bf Theorem}

\numberwithin{equation}{section}

\newcommand{\Ric}{\operatorname{Ric}}

\newcommand{\tr}{\operatorname{tr}}
\newcommand{\Id}{\operatorname{Id}}

\newcommand{\CP}{\mathbb{CP}}
\newcommand{\Sph}{\mathbb S}
\newcommand{\dv}{\,dV_g}
\newcommand{\lam}{\lambda_1}
\newcommand{\norm}[1]{\lvert #1\rvert}

\begin{document}

\title[Biorthogonal curvature on four-manifolds]{Biorthogonal curvature pinching\\ on four-manifolds}

\author{Xiaodong Cao}
\author{Ernani Ribeiro Jr}

\address{Department of Mathematics, Cornell University, Ithaca, NY 14853} \email{xiaodongcao@cornell.edu}

\address{Departamento de Matem\'atica, Universidade Federal do Cear\'a, Fortaleza, Brazil 60455-760}
\email{ernani@mat.ufc.br}

\thanks{X. Cao gratefully acknowledges OpenAI for providing
access to ChatGPT for Academic Researchers and Anthropic for
providing access to the Claude Team Plan for Scientists. E. Ribeiro Jr was partially supported by CNPq/Brazil - 305128/2025-6 and 351492/2025-9.}

\date{\today}

\begin{abstract}
We establish a spectral pinching criterion for closed oriented
four-manifolds with harmonic Weyl tensor and positive scalar
curvature, involving the maximum biorthogonal curvature, the product
of the largest eigenvalues of the two Weyl components, and the first positive
eigenvalue of the Laplacian. In a strict parameter range, the manifold
is conformally equivalent to the round sphere $\mathbb{S}^4$, locally
conformally flat and diffeomorphic to a connected sum of quotients of
$\mathbb{R}\times\mathbb{S}^3$, or homothetic to 
$\mathbb{CP}^2$ with the Fubini--Study metric. At the endpoint, the only additional possibility is a metric
whose universal cover is a product of constant-curvature surfaces. As an application, we show that a
positive lower Ricci bound together with a biorthogonal pinching
condition implies that the manifold is conformally equivalent to the round sphere $\mathbb{S}^4$ or homothetic to
$\mathbb{CP}^2$ with the Fubini--Study metric.
\end{abstract}

\maketitle

\section{Introduction}\label{sec:intro}
Four-dimensional manifolds exhibit remarkable phenomena at the intersection of geometry and topology. This is the dimension in which Euclidean space admits exotic smooth structures and the Hodge star operator acts as an involution on $2$-forms. For an oriented
Riemannian 4-manifold $(M^4,\,g)$, the latter property yields a conformally invariant decomposition of the bundle of $2$-forms $\Lambda^2=\Lambda^+\oplus\Lambda^-$, where \(\Lambda^\pm\) are the \((\pm1)\)-eigenspaces of the Hodge star operator. Accordingly, the Weyl tensor $W=W^+ \oplus W^-$ decomposes into its self-dual and anti-self-dual components, each acting as a trace-free symmetric endomorphism of $\Lambda^\pm.$ Moreover, the curvature operator $ \mathcal R$ admits the following decomposition 

\begin{equation}\label{eq:curv-decomp}
 \mathcal R=
\left(
  \begin{array}{c|c}
    \\
W^{+} +\frac{S}{12}Id & \mathcal B \\ [0.05cm]\hline\\

    \mathcal B^{\star} & W^{-}+\frac{S}{12}Id  \\[0.05cm]
  \end{array}
\right),
\end{equation} where $\mathcal B:\Lambda^-\to\Lambda^+$ stands for the traceless part of the Ricci curvature
and $S$ is the scalar curvature; see \cites{Besse,GompfStipsicz}. By the
Gauss--Bonnet--Chern and Hirzebruch signature formulas, these pieces determine the
Euler characteristic and signature of a closed manifold. The decomposition
(\ref{eq:curv-decomp}) thus provides a natural framework for relating curvature pinching to topological
restrictions and geometric rigidity.

Classifying four-manifolds under curvature pinching has a long history. Here we recall only a few works that place our results in context. 
The study of sectional curvature pinching goes back to
Rauch~\cite{Rauch} and the sphere theorem of Berger~\cite{Berger1}
and Klingenberg~\cite{Klingenberg}, whose differentiable version was proved much later by Brendle--Schoen~\cite{BS2009}. For rigidity
results under positive Ricci or scalar curvature, we refer
to~\cite{LeBrunNayataniNitta,Tani,GuXu2012,GuXu2014}. For isotropic
curvature, introduced by Micallef--Moore~\cite{MicallefMooore} and further investigated
in~\cite{MicallefWang,Noronha1997,Hamilton,Seshadri}, Brendle~\cite{Brendle} proved
that compact Eins\-te\-in manifolds with nonnegative isotropic curvature are locally
symmetric, and Chen--Tang--Zhu~\cite{ChenTangZhu} classified compact four-manifolds
with positive isotropic curvature up to diffeomorphism. Related classifications
under the curvature operator of the second kind were obtained by X.~Cao--Gursky--Tran~\cite{CGT} and Li~\cite{Li2,Li3}. For Eins\-tein four-manifolds, that is, those whose Ricci
tensor $\Ric$ satisfies $\Ric=\frac S4\,g$, sectional-curvature pinching and associated rigidity criteria have been established by, e.g., Berger \cite{Berger1}, Gursky--LeBrun~\cite{GurskyLeBrun}, Yang~\cite{Yang}, Costa~\cite{Costa}, and X.~Cao--Tran~\cite{CaoTran,CaoTran2}.

Every Einstein metric has \textit{harmonic Weyl tensor}, that is, $\delta W=0$
(cf.~\cite[Chapter~16, p.~432]{Besse}), but the converse fails; for instance,
locally conformally flat metrics and products of surfaces of constant curvature also
satisfy $\delta W=0$. This raises the well-known problem of \textit{understanding curvature pinching and rigidity under the harmonic Weyl tensor condition}. 

In this article, we address this problem
through pinching assumptions on the bior\-tho\-gonal curvature. We recall that the\textit{ biorthogonal curvature} of a two-plane
$P\subset T_xM$ at a point $x\in M^4$ is
\begin{equation}\label{eq:biorth-definition}
 K^\perp(P)=\frac{K(P)+K(P^\perp)}2,
\end{equation}
where $K$ denotes the sectional curvature and $P^\perp$ is the orthogonal complement
of $P$ in $T_xM$. At each point, we set
\begin{equation*}
K^\perp_{\min}=\min_{P\subset T_x M}K^{\perp}(P),\quad
K^\perp_{\max}=\max_{P\subset T_x M}K^{\perp}(P),\quad
k_2=\frac S4-K^\perp_{\min}-K^\perp_{\max}.
\end{equation*} It is known that the biorthogonal curvature $K^\perp$ depends only on the scalar curvature and the Weyl components $W^\pm$ (see Lemma \ref{lem:biorth}). Moreover, $K^\perp$ agrees with sectional curvature in the Einstein case; see~\cite{ST} and \cite[p.~753]{CostaRibeiro}. Biorthogonal curvature has therefore proved useful in four-dimensional pinching problems, from Seaman's orthogonal pinching estimates~\cite{Seaman} to Bettiol's examples of metrics with positive biorthogonal curvature on $\Sph^2\times\Sph^2$~\cite{Bettiol2014}, a condition also preserved under connected sums~\cite{Bettiol2017}. However, positivity alone is weak: the product of a circle and the unit round three-sphere $\mathbb S^1\times\mathbb S^3$ has $K^\perp\equiv 1/2$, while its Ricci tensor has a zero direction and its fundamental group is infinite. Some pinching conditions yield rigidity; in particular, strict $1/4$-pinching of $K^\perp$ implies positive isotropic curvature~\cite{Seaman}, as does $K^\perp_{\max}<S/6$~\cite{CostaRibeiro}. Costa and Ribeiro~\cite{CostaRibeiro} obtained an affirmative answer to Yau’s pinching problem \cite[Problem 12, p. 4]{Yau} in dimension four under a biorthogonal curvature hypothesis; see also \cite[Theorem 1.4]{Li}. We refer to \cite{CGT,CZ,CuiSun,Kim,Tran,WFF} for further related results.

In~\cite{Ribeiro}, Ribeiro proved that a closed oriented analytic four-dimensional manifold with $\delta W=0$ and positive scalar curvature satisfying
\begin{equation}\label{eq:old-pinching}
 K^\perp_{\min}\ge\frac{S^2}{24(S+3\lam)}
\end{equation}
is locally conformally flat or homothetically isometric to the complex projective space $\CP^2$ with the Fubini--Study metric. Here, $\lambda_1$ stands for the first positive eigenvalue of the Laplacian operator. \textit{Homothetically
isometric} means isometric after rescaling. Ribeiro's result implies that, for Einstein metrics normalized by $\Ric=g,$ the pinching constant considered by Yang \cite[Theorem 1.1]{Yang} and Costa \cite[Theorem 1.2]{Costa} can be improved to $1/12$ (cf.~\cite[Corollary 1]{Ribeiro}), a step toward a folklore conjecture on positively curved Einstein four-manifolds; see, e.g., \cite[p.~315]{GurskyLeBrun} and \cite[Conjecture~1]{Yang}. Subsequently, X. Cao--Tran~\cite{CaoTran2} obtained several harmonic-Weyl criteria involving the minimum, maximum, and ratio of biorthogonal curvatures.

To state our main result, let $w_1^\pm\le w_2^\pm\le w_3^\pm$ be the eigenvalues of $W^\pm$ and $|W^\pm|$
their Hilbert--Schmidt norms on $\Lambda^\pm$. Building on the spectral approach of
\cite{CostaRibeiro,CaoTran,Tran,Yang}, we derive a pinching criterion that couples
the maximum biorthogonal curvature with the largest eigenvalues of the two Weyl components. It establishes a complete rigidity classification, which also
captures the surface-product case at the endpoint. More precisely, we have the
following result.

\begin{theorem}\label{thm:class}
Let $(M^4,g)$ be a closed, connected, oriented four-dimensional Riemannian manifold
with $\delta W=0$ and positive scalar curvature. Suppose that, for some constant
$0\le\theta\le1$,
\begin{equation*}\tag{H1}\label{eq:H1sharp}
 K^\perp_{\max}
 \le
 \frac{S(2S+9\lambda_1)+36\theta\,w_3^+w_3^-}
      {12(S+3\lambda_1)}
 \qquad\text{on }M,
\end{equation*}
and that
\begin{equation*}\tag{H2}\label{eq:H2sharp}
 K^\perp_{\max}(p)\le\frac{S(p)}4
 \qquad\text{for some }p\in M.
\end{equation*}
Then one of the following assertions holds:
\begin{enumerate}
\item[(i)] $(M^4,g)$ is conformally diffeomorphic to the round sphere
$\mathbb S^4$.

\item[(ii)] $g$ is locally conformally flat, and $M^4$ is
diffeomorphic to a connected sum
\[
 \mathop{\#}_{i=1}^{k}
 \bigl((\mathbb R\times\mathbb S^3)/G_i\bigr),
 \qquad k\ge1,
\]
where each $G_i$ acts freely, properly discontinuously, and
cocompactly by orientation-preserving isometries of the standard
product.

\item[(iii)] $(M^4,g)$ is homothetically isometric to $\mathbb{CP}^2$
with the Fubini--Study metric.

\item[(iv)] $\theta=1$ and the universal Riemannian cover of $(M^4,g)$
is isometric to a product of two complete simply connected surfaces
of constant curvatures $c_1$ and $c_2$, with $c_1+c_2>0$.
In this case $S=2(c_1+c_2)$ is constant and
\[
 K^\perp_{\min}\equiv0,\quad
 K^\perp_{\max}\equiv\frac S4,\quad
 |W^+|=|W^-|=\frac{S}{2\sqrt6},\quad
 w_3^+=w_3^-=\frac S6.
\]
\end{enumerate}
In particular, alternative~\textup{(iv)} is excluded if
$K^\perp_{\min}>0$ at some point. When $\theta=0$,
\eqref{eq:H1sharp} implies \eqref{eq:H2sharp} at every point,
so the latter hypothesis may be omitted.
\end{theorem}

We highlight three features of Theorem~\ref{thm:class}:

\begin{enumerate}
\item[(a)] it gives the full classification in the smooth category, beyond
half-conformal flatness and without the analyticity assumed in
\cite{Ribeiro}; for $\theta=0$, condition~\eqref{eq:H1sharp} already appears
in \cite[Theorem~1.2(1)]{CaoTran2}, where half-conformal flatness is proved; 
\item[(b)] for $\theta>0$, the product $w_3^+w_3^-$ relaxes the algebraic
pinching condition, and the surface-product models appear exactly at the
endpoint $\theta=1$ (see Example~\ref{prop:endpoint} and Figure~\ref{fig:pinching-regions});
\item[(c)] it follows from the coupled spectral matrix condition of
Theorem~\ref{prop:matrix-classification}, which links the two Weyl
components through $\lambda_1$ and also contains the norm-based oscillation
criteria (see Remark~\ref{rem:sharp-comparison}); by contrast, the rigidity
results in \cite[Theorem~4.2]{MicallefWang} and \cite[Theorem~5.3]{Tran}
impose a pointwise bound on $w_3^+$ alone and do not involve $\lambda_1$.
\end{enumerate}

\begin{remark}\label{rem:comparison-main}
When $\theta=0$, condition~\eqref{eq:H1sharp} is equivalent to $$\frac{K^\perp_{\min}+k_2}{2}\ \ge \frac{S^2}{24(S+3\lambda_1)}.$$
Since $k_2\ge K^\perp_{\min}$, condition~\eqref{eq:old-pinching} implies the
hypotheses of Theo\-rem~\ref{thm:class}, which therefore recovers the
classification in \cite[Theorem~1.3]{Ribeiro} without ana\-lyticity.
\end{remark}

The first positive eigenvalue is rarely known explicitly, so it is useful to replace it by
a curvature bound. Inspired by~\cite{CaoTran,Yang}, we assume $\Ric\ge\rho g$ with $\rho>0$;
Lichnerowicz's estimate $\lambda_1\ge4\rho/3$ then turns Theorem~\ref{thm:class}
into the following classification.

\begin{corollary}\label{cor:positive-ricci}
Let $(M^4,g)$ be a complete, connected, oriented, four-dimensional Riemannian manifold with
$\delta W=0$. Suppose that $\Ric\ge\rho g$ for some constant
$\rho>0$, and that
\begin{equation}\label{eq:ricci-kmax}
K^\perp_{\max}\ \le\ \frac{S(S+6\rho)}{6(S+4\rho)}\quad\text{on } M,
\end{equation}
or, equivalently,
\begin{equation}\label{eq:ricci-average-pinching}
\frac{K^\perp_{\min}+k_2}{2}\ge\frac{S^2}{24(S+4\rho)}
\qquad\text{on }M.
\end{equation}
Then one of the following assertions holds:
\begin{enumerate}
\item[(i)] $(M^4,\,g)$ is conformally diffeomorphic to the round
sphere $\mathbb S^4$.
\item[(ii)] $(M^4,\,g)$ is homothetically isometric to
$\mathbb{CP}^2$ with the Fubini--Study metric.
\end{enumerate}
If, in addition, $S$ is constant, then $(M^4,\,g)$ is homothetically
isometric to the round sphere $\mathbb S^4$ or to
$\mathbb{CP}^2$ with the Fubini--Study metric.
\end{corollary}

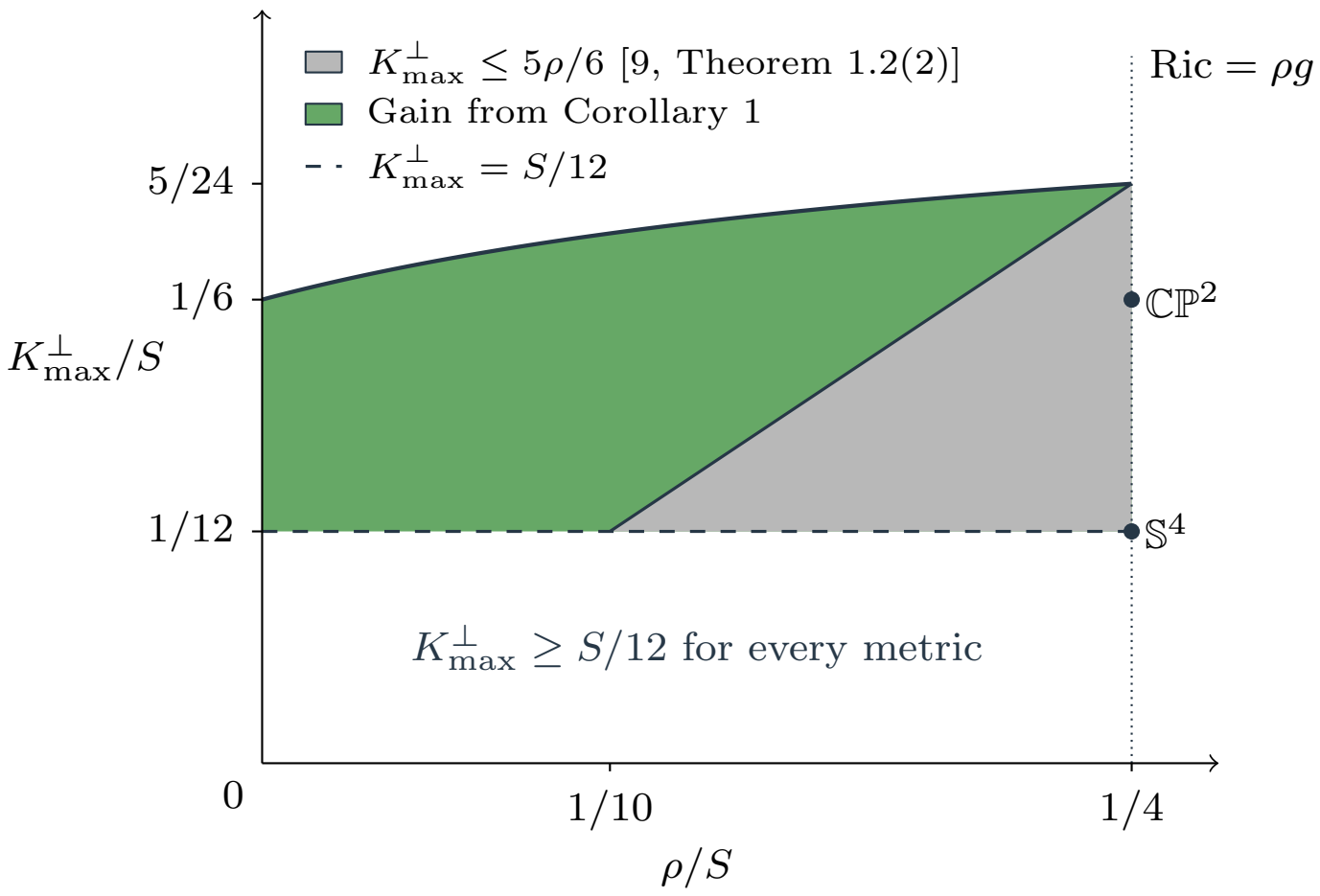
\begin{figure}[!htbp]
\centering
\begin{tikzpicture}[
  x=1cm, y=.8cm,
  font=\footnotesize,
  line join=round,
  model label/.style={fill=white,inner sep=1pt}
]
  % Drawing coordinates are X = 24 rho/S and Y = 24 K_max/S.
  % Then S >= 4 rho means X <= 6, K_max >= S/12 means Y >= 2,
  % (1.4) reads Y <= 6(4+X)/(6+X), and K_max <= 5 rho/6 reads Y <= 5X/6.

  % Corollary 1 region.
  \fill[pinchGreen] (0,2) -- (0,4)
    -- plot[domain=0:6,samples=121,variable=\t] ({\t},{6*(4+\t)/(6+\t)})
    -- (6,2) -- cycle;
  % Region of [9, Theorem 1.2(2)].
  \fill[pinchGray] (2.4,2) -- (6,5) -- (6,2) -- cycle;

  % Boundaries.
  \draw[pinchInk,thick]
    plot[domain=0:6,samples=121,variable=\t] ({\t},{6*(4+\t)/(6+\t)});
  \draw[pinchInk,semithick] (2.4,2) -- (6,5);
  \draw[pinchInk,dashed,semithick] (0,2) -- (6,2);
  \draw[pinchInk,densely dotted] (6,0) -- (6,6.1);
  \node[right] at (6,6.0) {$\mathrm{Ric}=\rho g$};
  \node[pinchInk] at (3,1) {$K^\perp_{\max}\ge S/12$ for every metric};
  % Axes and ticks.
  \draw[->] (0,0) -- (6.6,0);
  \draw[->] (0,0) -- (0,6.5);
  \foreach \i/\v in {2.4/{1/10},6/{1/4}}{
    \draw (\i,0) -- ++(0,-.07) node[below] {$\v$};}
  \foreach \i/\v in {2/{1/12},4/{1/6},5/{5/24}}{
    \draw (0,\i) -- ++(-.07,0) node[left] {$\v$};}
  \node[below left] at (0,0) {$0$};
  \node at (3,-.9) {$\rho/S$};
  \node[anchor=east] at (-.55,3.5) {$K^\perp_{\max}/S$};

  % Einstein models.
  \foreach \p in {(6,2),(6,4)}{\fill[pinchInk] \p circle[radius=1.6pt];}
  \node[right,model label] at (6.05,2) {$\mathbb{S}^4$};
  \node[right,model label] at (6.05,4) {$\mathbb{CP}^2$};

  % Legend.
  \begin{scope}[shift={(.3,6.05)},font=\scriptsize]
    \foreach \h/\band/\txt in {
      0/pinchGray/{$K^\perp_{\max}\le 5\rho/6$ \cite[Theorem~1.2(2)]{CaoTran2}},
      -.45/pinchGreen/{Gain from Corollary~\ref{cor:positive-ricci}}}{
      \filldraw[fill=\band,draw=pinchInk,line width=.4pt]
        (0,{\h-.09}) rectangle (.25,{\h+.09});
      \node[right] at (.3,\h) {\txt};}
    \draw[pinchInk,dashed,semithick] (0,-.9) -- (.25,-.9);
    \node[right] at (.3,-.9) {$K^\perp_{\max}=S/12$};
  \end{scope}
\end{tikzpicture}
\caption{Pointwise comparison under $\Ric\ge\rho g$.
The regions describe algebraic
conditions: gray represents $K_{\max}^{\perp}\le5\rho/6$ in \cite[Theorem~1.2(2)]{CaoTran2} and green shows the gain
from \eqref{eq:ricci-kmax}.}
\label{fig:ricci-comparison}
\end{figure}

\begin{remark}\label{rem:comparison-positive-ricci}
Corollary~\ref{cor:positive-ricci} extends the curvature criterion
in \cite[Corollary~1]{Ribeiro} without assuming analyticity.
Indeed, because $k_2\ge K^\perp_{\min}$ and $S\ge4\rho$, one deduces that
\[
\frac{K^\perp_{\min}+k_2}{2}
\ge\frac{2K^\perp_{\min}+k_2}{3}\ge K^\perp_{\min}
\qquad \hbox{and}\qquad
\frac{S^2}{24(S+4\rho)}\le\frac{S^2}{192\rho}.
\]
Hence the earlier bound $K^\perp_{\min}\ge S^2/(192\rho)$
implies~\eqref{eq:ricci-average-pinching}. The same is true of
the intermediate weighted condition
\begin{equation}\label{eq:ricci-weighted-pinching}
2K^\perp_{\min}+k_2
\ge S^2/\left(8(S+4\rho)\right),
\end{equation}
which is equivalent to the oscillation bound
\begin{equation}\label{eq:ricci-oscillation-pinching}
K^\perp_{\max}-K^\perp_{\min}
\le\frac{S(S+8\rho)}{8(S+4\rho)}.
\end{equation}

   Corollary~\ref{cor:positive-ricci} also improves \cite[Theorem~1.2(2)]{CaoTran2}, where
   $\mathrm{Ric}\ge\rho g$ and $K^\perp\le (5/6)\rho$ yield half-conformal flatness.
   Since $S\ge 4\rho,$ we have $S(S+6\rho)\ge 5\rho(S+4\rho),$ so the bound in~\eqref{eq:ricci-kmax} is at least $(5/6)\rho$, with equality only where $S=4\rho$, and the conclusion is a classification rather than half-conformal
flatness; see Figure \ref{fig:ricci-comparison}. In general, the spherical alternative holds only up to conformal
equivalence; when $S$ is constant, Tani's theorem~\cite{Tani} upgrades it to the
round metric.

   For Einstein metrics normalized by $\mathrm{Ric}=g$, so that $K^\perp=K$, $S=4$ and
   $\rho=1$, condition~(\ref{eq:ricci-oscillation-pinching}) reads $K_{\max}-K_{\min}\le3/4$. It contains the case
   $K_{\min}\ge1/12$ of \cite{Ribeiro}, which improved the earlier bounds
   of \cite{Yang} and \cite{Costa}. In this case,
   Corollary~\ref{cor:positive-ricci} reduces to $K_{\max}\le5/6$, which recovers Cao--Tran’s criterion
   \cite[Corollary~1.3(2)]{CaoTran2}, with the strict counterpart appearing in \cite[Corollary 1.3(ii)]{CuiSun}.

By a compactness argument, Proposition~\ref{prop:einstein-gap}  (in Section~\ref{secProofThm3})
shows that, among closed oriented Einstein four-manifolds
normalized by $\Ric=g$, other than the round sphere $\mathbb S^4$ and
$\mathbb{CP}^2$ with the Fubini--Study metric, the maximum
sectional curvature attains a minimum $\kappa_*$ satisfying
$5/6<\kappa_*\leq1$.
   
\end{remark}

We point out that conditions~\eqref{eq:H1sharp} and~\eqref{eq:H2sharp} imply positive
semidefiniteness of the symmetric matrix field
\begin{equation}\label{eq:Hsharp-intro}
\mathcal H^\sharp=
\left(
 \begin{array}{c|c}
 \\
S+3\lambda_1-6w_3^+&-3\lambda_1\\ [0.05cm]\hline\\
-3\lambda_1&S+3\lambda_1-6w_3^-\\ [0.05cm]
\end{array}
\right).
\end{equation}
As we will see later, Theorem~\ref{prop:matrix-classification}, stated and proved in Section~\ref{sec:class},
classifies closed oriented four-manifolds with harmonic Weyl tensor satisfying
$\mathcal H^\sharp\ge0$, 
without any additional biorthogonal pinching condition, sign assumption on the scalar curvature, or analyticity
assumption. When neither Weyl component vanishes identically, this
condition forces both components to be parallel and yields
the surface-product alternative.

\vspace{0.20cm}
The remainder of the paper is organized as follows.
Section~\ref{sec:alg} establishes the algebraic estimates and
collects the differential and spectral tools used in the proofs.
Section~\ref{sec:proofA} develops the regularized balancing
inequality and the norm-based oscillation criteria;
Examples~\ref{ex:mixed} and~\ref{ex:middle} separate the algebraic
contributions of the mixed Weyl term and the middle-curvature gap.
Section~\ref{sec:class} proves the spectral matrix classification
in Theorem~\ref{prop:matrix-classification}.
Finally, Section~\ref{secProofThm3} proves Theorem~\ref{thm:class}, Corollary~\ref{cor:positive-ricci} and Proposition \ref{prop:einstein-gap}, records the endpoint models, and compares the spectral and oscillation hypotheses. 

\section{Algebraic and analytic preliminaries}
\label{sec:alg}

In this section, we shall establish the pointwise estimates relating
biorthogonal curvature to the Weyl norms and collect the differential
and spectral tools used in the proofs. Particular attention is given to the Weitzenb\"ock formulas,
the refined Kato inequality, and the unique continuation and
spectral arguments used in the rigidity proofs in Section~\ref{sec:class}.

Throughout the paper, all manifolds are connected and oriented, all
metrics are smooth, and a manifold is closed if it is compact and has
no boundary. Our sign convention is such that the unit sphere has
sectional curvature $1$. We denote by $S$ the scalar curvature, by
$E=\Ric-\frac{S}{4}g$ the traceless Ricci tensor, and by $\dv$ the
Riemannian volume measure. The inner product on $\Lambda^2$ makes $e_i\wedge e_j$, $i<j$, orthonormal for an orthonormal tangent frame. As already mentioned, the Weyl components act as trace-free symmetric endomorphisms of the rank-three bundles $\Lambda^\pm$. We use their Hilbert--Schmidt endomorphism norms:
\[
u=|W^+|,\qquad v=|W^-|,\qquad
|W|^2=u^2+v^2=\frac14 W_{ijkl}W^{ijkl}.
\]
Thus the four-index tensor norm squared is four times our Weyl norm squared. Determinants and eigenvalues below always refer to the endomorphisms of $\Lambda^\pm$.

We now fix a point $x\in M^4$ and diagonalize $W^\pm$ such that $$w_1^\pm\le w_2^\pm\le w_3^\pm$$ are the eigenvalues of $W^\pm.$ They therefore satisfy
\[
\sum_{i=1}^3w_i^\pm=0\qquad \hbox{and} \quad|W^\pm|^2=\sum_{i=1}^3(w_i^\pm)^2.
\]
Next, we set
\begin{equation}
\label{setexpressions222}
k_1=K^\perp_{\min},\qquad k_3=K^\perp_{\max},\qquad
k_2=\frac S4-k_1-k_3,
\qquad d=k_3-k_1.
\end{equation}

Both of the following lemmas are pointwise and purely
algebraic; they require neither compactness nor the
hypothesis $\delta W=0$. The first expresses $k_2$ in terms of the Weyl eigenvalues and shows that $k_1\le k_2\le k_3;$ see \cite{CostaRibeiro} and \cite{LeBrunInv}*{Sec. 5}.

\begin{lemma}[\cite{CostaRibeiro}]
\label{lem:biorth}
$K^\perp_{\min}$ and $K^\perp_{\max}$ are attained, and
\begin{equation}\label{eq:k-eigen}
 k_i=\frac S{12}+\frac{w_i^++w_i^-}2,\qquad i=1,2,3 .
\end{equation}
In particular, $k_1+k_2+k_3=S/4$ and the $k_i$ do not depend on $\mathcal B$.
\end{lemma}

By~\eqref{eq:k-eigen}, the oscillation $d$ measures the spread of the averaged spectrum $$\frac12\left(w_i^++w_i^-\right).$$ The next lemma is an algebraic estimate used in the oscillation criteria.

\begin{lemma}\label{lem:norms}
On any oriented Riemannian four-manifold $(M^4,\,g)$, we have
\begin{equation}\label{eq:norm-osc}
 |W^+| + |W^-|\ \le\ \sqrt{\frac83}\,d\ \le\ \sqrt6\left(\frac S6-2K^\perp_{\min}\right).
\end{equation}
\end{lemma}
\begin{proof}
For a trace-free symmetric $3\times3$ matrix with eigenvalues $\mu_1\le\mu_2\le\mu_3$ and gaps $\rho=\mu_2-\mu_1$, $\varsigma=\mu_3-\mu_2$, we obtain
\[
 \sum_{i=1}^{3}\mu_i^2=\frac13\sum_{i<j}(\mu_i-\mu_j)^2=\frac23\left(\rho^2+\rho\varsigma+\varsigma^2\right)\le\frac23 \left(\rho+\varsigma\right)^2.
\]
From this, it follows that $$\norm{W^\pm}\le\sqrt{\frac{2}{3}}\,\left(w_3^\pm-w_1^\pm\right).$$ By~\eqref{eq:k-eigen}, one sees that $$(w_3^+-w_1^+)+(w_3^--w_1^-)=2d,$$ which proves the first inequality.

For the second one, put $r=k_2-k_1\ge0$ and note that $$d+r=k_3+k_2-2k_1=\frac{S}{4}-3k_1=\frac32\left(\frac{S}{6}-2k_1\right),$$ which finishes the proof.
\end{proof}

 Since the Hodge star operator is parallel, harmonicity passes to the two Weyl components.

\begin{lemma}[\cite{Derdzinski}*{Eq. (14)}]
\label{lem:half-harmonic} Let $(M^4,\,g)$ be an oriented, four-dimensional Riemannian manifold. If $\delta W=0$, then $\delta W^+=\delta W^-=0$.
\end{lemma}
%\begin{proof}
%Let $\Pi_\pm=(\Id\pm*)/2$ act on the last pair of indices. Since $W$ preserves $\Lambda^\pm$, we have $W^\pm=W\Pi_\pm$, and taking into account that %the Hodge star operator $*$ is parallel, one concludes that $$\delta W^\pm=(\Id\otimes\Pi_\pm)\,\delta W=0.$$
%\end{proof}

For $\delta W^\pm=0$, the tensor-valued Weitzenb\"ock equation is given by
\begin{equation}\label{eq:tensor-weitzenbock}
\Delta^\nabla W^\pm=\frac S2W^\pm-6(W^\pm)^2
+2|W^\pm|^2\Id_{\Lambda^\pm};
\end{equation}
see, e.g.,~\cite{Derdzinski,Gursky}. Here, $\Delta=\operatorname{div}\nabla$ acts on functions and $\Delta^\nabla=\operatorname{tr}_g\nabla^2$ on tensors. 
Next, since $$\tr \left(W^\pm\right)=0\qquad\hbox{and}\qquad \tr \left((W^\pm)^3\right)=3\det W^\pm,$$ the inner product with $2W^\pm$ gives the classical {\it Weitzenb\"ock formula} (see \cite{Derdzinski}):
\begin{equation}\label{eq:weitzenbock}
\Delta|W^\pm|^2=2|\nabla W^\pm|^2+S|W^\pm|^2-36\det W^\pm.
\end{equation}

We also use the refined Kato inequality
\begin{equation}\label{eq:kato}
|\nabla W^\pm|^2\ge\frac53\,|\nabla|W^\pm||^2
\qquad\text{on }\{W^\pm\ne0\};
\end{equation}
see~\cite{Gursky} and~\cite[Remark~2.1]{Fu}. We note that the factor $5/3$ is unchanged by the Weyl norm convention.

We now recall the following algebraic lemma.

\begin{lemma}
\label{lem:determinant}
If $A$ is a trace-free symmetric endomorphism of a three-dimensional Euclidean space, then
\begin{equation}\label{eq:det-bound}
\det A\le\frac{\sqrt6}{18}\,|A|^3.
\end{equation}
If $A\ne0$, equality holds precisely when its ordered eigenvalues are $(-a,-a,2a)$ for some $a>0$.
\end{lemma}
\begin{proof}
The argument here is standard. By homogeneity, assume $|A|^2=1$. Write its eigenvalues as $\mu_1\leq \mu_2\leq \mu_3$. Their product attains a maximum on the compact set
$\sum\mu_i=0$, $\sum\mu_i^2=1$. At an extremum, Lagrange multipliers give
\[
\mu_j\mu_k=\alpha+2\beta\mu_i,\quad \hbox{for}\quad \{i,j,k\}=\{1,2,3\}.
\]
Subtracting two such equations, one deduces that
$$(\mu_i-\mu_j)(\mu_k+2\beta)=0.$$
If all three eigenvalues were distinct, these identities would force them all to equal $-2\beta$, which is a contradiction. Thus two eigenvalues coincide, and the constraints give the triple $(a,a,-2a)$ with $a=\pm1/\sqrt6$. Hence, the maximum product is $1/(3\sqrt6)=\sqrt6/18$, attained at the ordered triple $$\left(\frac{-1}{\sqrt6},\frac{-1}{\sqrt6},\frac{2}{\sqrt6}\right).$$ Therefore, the proof follows by rescaling.
\end{proof}

In the sequel, we prove a useful lemma for four-dimensional Riemannian ma\-ni\-folds satisfying $\delta W^\pm=0.$ This formulation permits the regularizations used in Section~\ref{sec:proofA} without any assumption on the geometry of the zero set.

\begin{lemma}\label{lem:scalar-ineq}
Let $(M^4,\,g)$ be an oriented Riemannian four-manifold with $\delta W^\pm=0.$ Then, almost everywhere,
\begin{equation}\label{eq:scalar-ineq}
\Delta\, |W^\pm|^2 \ge\frac{10}{3}|\nabla |W^\pm||^2+|W^\pm|^2\left(S-2\sqrt6\,|W^\pm|\right).
\end{equation}
\end{lemma}
\begin{proof}
The norm $|W^\pm|$ is locally Lipschitz, while $|W^\pm|^2$ is smooth. The weak gradient of a Lipschitz function vanishes almost everywhere on any level set; in particular, $$\nabla |W^\pm|=0\,\,\,\,\hbox{ almost everywhere on}\,\,\,\,\{|W^\pm|=0\}.$$ Consequently~\eqref{eq:kato} gives the required estimate almost everywhere, including this zero set. Substituting it and~\eqref{eq:det-bound} into~\eqref{eq:weitzenbock} proves~\eqref{eq:scalar-ineq}. 
\end{proof}

A symmetric tensor $T$ is Codazzi if $$(\nabla_X T)(Y,Z)=(\nabla_Y T)(X,Z)$$ for all vector fields $X,\,Y,\,Z;$ see \cite{Petersen}. The other ingredient of the smooth classification is a pointwise consequence of the Codazzi equation.

\begin{lemma}[\cite{Derdzinski1988}]
\label{lem:codazzi-spectra}
Let $(M^4,\,g)$ be an oriented, four-dimensional Riemannian manifold. If $\delta W=0$, then at every point where $E\ne 0$, the endomorphisms $W^+$ and $W^-$ have identical spectra, including multiplicities. In particular, $|W^+|=|W^-|$ at such a point.
\end{lemma}
\begin{proof}
The contracted second Bianchi identity shows that $\delta W=0$ is equivalent, in
dimension four, to the Codazzi equation for
\[
P=\Ric-\frac S6g.
\]
Its trace is $S/3$, so its trace-free part is
$P-\frac14(\tr P)g=\Ric-\frac{S}{4}g=E$. Hence $P$ is a multiple of $g$ exactly
where $E=0$. By a result of Derdzi\'nski~\cite[Lemma~2 and Corollary~1]{Derdzinski1988},
the two Weyl components have identical spectra at each point where a Codazzi
tensor is not a multiple of the metric. Applying this to $P$ gives the assertion.
\end{proof}

Notice that the argument above requires no analyticity or constancy of $S.$ For related rigidity results for Codazzi tensors under
constancy assumptions on their trace invariants, see
Cheng--Lipa--Zhou~\cite{Zhou} and the
references therein.

In the sequel, we establish a unique continuation lemma.

\begin{lemma}
\label{lem:uc}
Let $(M^4,g)$ be a connected, oriented, four-dimensional Riemannian manifold. If $\delta W^\pm=0$ and $W^\pm$ vanishes
on a nonempty open set, then $W^\pm\equiv0$.
\end{lemma}

\begin{proof}
Choose a coordinate chart $\widetilde\Omega$ carrying a smooth local
frame, and a connected open set $\Omega$ with compact closure in $\widetilde\Omega$. Throughout the proof, $C>0$ denotes
a constant depending on the chosen neighborhood and frame,
which may change from line to line.

Since $S$ and $W^\pm$ are bounded on $\Omega$, the
tensor-valued Weitzenb\"ock equation
\eqref{eq:tensor-weitzenbock} gives
\[
|\Delta^\nabla W^\pm|\le C|W^\pm|.
\]
Let $U$ denote the vector of components of $W^\pm$ in
the chosen frame. Expanding the connection Laplacian,
whose lower-order coefficients are bounded on $\Omega$,
yields
\[
\left|g^{ij}\partial_i\partial_j U\right|
\le C\bigl(|DU|+|U|\bigr).
\]
Here $DU$ denotes the ordinary first derivatives of the
components, and the norms are Euclidean component norms.
The operator $g^{ij}\partial_i\partial_j$ has smooth
coefficients, is uniformly elliptic on $\Omega$, and acts
componentwise. Thus Aronszajn's unique-continuation
theorem for systems applies; see
\cite[Remark~3, p.~248]{Aronszajn}.

To obtain the global conclusion, let $\mathcal Z$ be the
set of points having a neighborhood on which $W^\pm$
vanishes identically. This set is nonempty and open.
If $p\in\overline{\mathcal Z}$, choose $\Omega$ as above
containing $p$. Then $W^\pm$ vanishes on a nonempty open
subset of $\Omega$, so unique continuation gives
$W^\pm=0$ throughout $\Omega$. Hence $\mathcal Z$ is
also closed, and connectedness implies $\mathcal Z=M$.

\end{proof}

On a closed connected manifold $M,$ the first positive eigenvalue of the Laplacian operator $-\Delta$ is given by
\[
\lambda_1=\inf_{\substack{z\in H^1(M)\setminus\{0\}\\ \int_Mz\dv=0}}
\frac{\int_M|\nabla z|^2\dv}{\int_Mz^2\dv}>0.
\]
Here $H^1(M)$ consists of square-integrable functions with square-integrable weak gradient. Thus every mean-zero $z\in H^1(M)$ satisfies
\begin{equation}\label{eq:poincare}
\int_M|\nabla z|^2\dv\ge\lambda_1\int_Mz^2\dv.
\end{equation}
We shall use equality in this inequality, including the possibility $z=0$. For completeness, define
$$\mathcal E(z)=\int_M \left(|\nabla z|^2-\lambda_1z^2 \right)\dv$$ on the mean-zero subspace. If $\mathcal E(z)=0$, the nonnegativity of $\mathcal E(z+t\psi)$ for every mean-zero $\psi\in H^1(M)$ and every real $t$ gives
\[
\int_M\langle\nabla z,\nabla\psi\rangle\dv
=\lambda_1\int_Mz\psi\dv.
\]
Subtracting the mean from an arbitrary test function leaves this identity unchanged. Hence $-\Delta z=\lambda_1z$ weakly; elliptic regularity makes $z$ smooth. Conversely, testing this equation with $z$ gives equality in~\eqref{eq:poincare}.

The following algebraic refinement retains the gap between the two smallest Weyl
eigenvalues. It will be used for the spectral matrix criterion in
Section~\ref{sec:class}.

\begin{lemma}\label{lem:refined-det}
Let $A$ be a trace-free symmetric endomorphism of a three-dimensional
Euclidean space with ordered eigenvalues $a_1\le a_2\le a_3$. Then $a_3\ge0$,
\begin{equation}\label{eq:refined-det}
6a_3|A|^2-36\det A=12\,a_3\,\left(a_2-a_1\right)^2\ \ge\ 0,
\end{equation}
and $6a_3\le 2\sqrt6\,|A|$. If $A\neq0$, equality holds in either inequality
if and only if $a_1=a_2$.
\end{lemma}
 
\begin{proof}
Since $a_1+a_2+a_3=0$, we have $a_3\ge0$ and
$$|A|^2=\left(a_1+a_2\right)^2-2a_1a_2+a_3^2=2a_3^2-2a_1a_2.$$ From this, it follows that
\[
\begin{aligned}
a_3|A|^2-6\det A
&=2a_3^3-8a_1a_2a_3\\
&=2a_3\bigl((a_1+a_2)^2-4a_1a_2\bigr)\\
&=2a_3(a_2-a_1)^2,
\end{aligned}
\]
which gives \eqref{eq:refined-det}. Moreover,
$$|A|^2=a_1^2+a_2^2+a_3^2\ge\frac12 \left(a_1+a_2\right)^2+a_3^2=\frac32a_3^2,$$ with
equality if and only if $a_1=a_2$; thus $$6a_3\le 6\sqrt{2/3}\,|A|=2\sqrt6\,|A|.$$
If $A\neq0$, then $a_3>0$, so equality in \eqref{eq:refined-det} also forces
$a_1=a_2$.
\end{proof}
 
Comparing with Lemma~\ref{lem:determinant}, the estimate $$36\det A\le 6a_3|A|^2$$ is
sharper than $$36\det A\le 2\sqrt6\,|A|^3;$$ it is the reaction estimate used by
Micallef--Wang \cite[Theorem~4.2]{MicallefWang}; see also \cite[Lemma 4.1]{CuiSun} and \cite[(2.7)]{CRH2026}. The ordered eigenvalues $w_3^\pm$ are
continuous, and $$0\le 6w_3^\pm\le 2\sqrt6\,|W^\pm|.$$ Thus, we obtain the following lemma. 
 
\begin{lemma}\label{lem:refined-weitz}
Let $(M^4,g)$ be an oriented, four-dimensional Riemannian manifold. Suppose $\delta W^\pm=0$. Then, almost everywhere,
\begin{equation}\label{eq:refined-weitz}
\Delta|W^\pm|^2\ \ge\ \frac{10}{3}\bigl|\nabla|W^\pm|\bigr|^2
+|W^\pm|^2\bigl(S-6w_3^\pm\bigr)+12\,w_3^\pm\bigl(w_2^\pm-w_1^\pm\bigr)^2 .
\end{equation}
\end{lemma}
 
\begin{proof}
Equations~\eqref{eq:weitzenbock}
and~\eqref{eq:refined-det} give
\[
\Delta |W^\pm|^2
=2|\nabla W^\pm|^2+|W^\pm|^2\left(S-6w_3^\pm\right)
+12w_3^\pm\left(w_2^\pm-w_1^\pm\right)^2.
\]
Therefore, on $\{|W^\pm|>0\}$, the refined Kato inequality~\eqref{eq:kato}
yields $$2|\nabla W^\pm|^2\ge \frac{10}{3}|\nabla |W^\pm||^2.$$ The locally Lipschitz function $|W^\pm|$ has weak gradient zero almost
everywhere on $\{|W^\pm|=0\}$; there all eigenvalues vanish and the
displayed identity has nonnegative right-hand side. This proves
the assertion almost everywhere, including the zero set.
\end{proof}

\section{Balanced Weitzenb\"ock inequalities and oscillation criteria}
\label{sec:proofA}

In this section, we derive a regularized balancing inequality for the Weyl norms
and combine it with the algebraic estimates of Section~\ref{sec:alg}
to prove the oscillation criterion in Proposition~\ref{thm:main}.
The gradient terms retained in this inequality are used in
Section~\ref{sec:class}, where the Weyl eigenvalue gaps yield a
stronger matrix inequality. We conclude with two algebraic examples
that distinguish the contribution of the mixed Weyl term from that
of the middle-curvature gap.

We first regularize the cube roots of the Weyl norms to
obtain an integrated estimate valid across their zero sets.

\begin{lemma}\label{lem:one-comp}
Let $(M^4,g)$ be a closed, oriented, four-dimensional Riemannian manifold with $\delta W=0$, and let $u=\norm{W^+}$ or $u=\norm{W^-}$, $\varepsilon>0$, and $f_\varepsilon=(u^2+\varepsilon)^{1/6}$. Then
\[
 0\ge\int_Mu^2(u^2+\varepsilon)^{-2/3}\left(S-2\sqrt6\,u\right)\dv+6\int_M\norm{\nabla f_\varepsilon}^2\dv.
\]
\end{lemma}

\begin{proof}
Put $w=u^2$. Although $u$ is only locally Lipschitz in
general, $w$ is smooth. Since $\varepsilon>0$, the functions
$(w+\varepsilon)^{1/3}$ and
$f_\varepsilon=(w+\varepsilon)^{1/6}$ are smooth as well.

By \eqref{eq:scalar-ineq}, we have, almost everywhere,
\begin{equation}
\label{eqKey12f}
\Delta w\ge \frac{10}{3}|\nabla u|^2
+w\left(S-2\sqrt6\,u\right).
\end{equation}
Using that $|\nabla w|^2=4w|\nabla u|^2$ almost everywhere,
the chain rule and (\ref{eqKey12f}) imply
\begin{align*}
\Delta(w+\varepsilon)^{1/3}
={}&
\frac13(w+\varepsilon)^{-2/3}\Delta w
-\frac29(w+\varepsilon)^{-5/3}|\nabla w|^2\\
\ge{}&
\frac13w(w+\varepsilon)^{-2/3}\left(S-2\sqrt6\,u\right)\\
&+\frac{10}{9}(w+\varepsilon)^{-2/3}|\nabla u|^2
-\frac89w(w+\varepsilon)^{-5/3}|\nabla u|^2\\
={}&
\frac13w(w+\varepsilon)^{-2/3}\left(S-2\sqrt6\,u\right)\\
&+\frac29w(w+\varepsilon)^{-5/3}|\nabla u|^2
+\frac{10\varepsilon}{9}
(w+\varepsilon)^{-5/3}|\nabla u|^2.
\end{align*}
Since $M$ is closed, integration yields
\begin{eqnarray}
\label{eqkhkehe11a}
0&\geq &
\frac13\int_M
w(w+\varepsilon)^{-2/3}\left(S-2\sqrt6\,u\right)\dv +\frac29\int_M
w(w+\varepsilon)^{-5/3}|\nabla u|^2\dv\nonumber\\
&&+\frac{10\varepsilon}{9}\int_M
(w+\varepsilon)^{-5/3}|\nabla u|^2\dv.
\end{eqnarray}
Moreover, one easily verifies
\[
|\nabla f_\varepsilon|^2
=\frac1{36}\left(w+\varepsilon\right)^{-5/3}|\nabla w|^2
=\frac19w\left(w+\varepsilon\right)^{-5/3}|\nabla u|^2
\]
almost everywhere. Plugging this into (\ref{eqkhkehe11a}), discarding the last nonnegative
integral and multiplying by three, we obtain the asserted inequality.
\end{proof}

Balancing the two component estimates yields the matrix
inequality, while retaining the remainder terms needed
for endpoint rigidity.

\begin{proposition}
\label{prop:balanced}
Let $(M^4,g)$ be a closed, connected, oriented, four-dimensional Riemannian manifold with $\delta W=0$ such that neither Weyl component vanishes identically. Set
\[
f=u^{1/3},\qquad h=v^{1/3},\qquad
t=\frac{\int_M f\dv}{\int_M h\dv}>0,\qquad a=S+3\lambda_1,
\]
and define the norm-based matrix and its balanced quadratic form by
\begin{equation}\label{eq:H}
\mathcal{H}=\begin{pmatrix}a-2\sqrt6u&-3\lambda_1\\-3\lambda_1&a-2\sqrt6v\end{pmatrix},
\qquad \xi=\begin{pmatrix}f\\th\end{pmatrix},\qquad Q=\langle \mathcal{H}\xi,\xi\rangle.
\end{equation} Then $f,h\in H^1(M)$ and
\begin{align}\label{eq:balanced-remainders}
0\ge{}&\int_M Q\dv+3\int_M|\nabla(f+th)|^2\dv\notag\\
&+3\left\{\int_M|\nabla(f-th)|^2\dv-\lambda_1\int_M(f-th)^2\dv\right\}.
\end{align}
The last two terms are nonnegative. In particular,
\begin{equation}\label{eq:balanced}
0\ge\int_M\left[\left(a-2\sqrt6u\right)u^{2/3}-6\lambda_1t u^{1/3}v^{1/3}
+\left(a-2\sqrt6v\right)t^2v^{2/3}\right]\dv.
\end{equation}
\end{proposition}
\begin{proof}
Let 
\begin{equation*}
    f_\varepsilon=(u^2+\varepsilon)^{1/6},\qquad h_\varepsilon=(v^2+\varepsilon)^{1/6}\qquad \hbox{and}\qquad t_\varepsilon=\frac{\int_M f_\varepsilon\dv}{\int_M h_\varepsilon\dv}.
\end{equation*} Thus, the difference $z_\varepsilon=f_\varepsilon-t_\varepsilon h_\varepsilon$ has zero mean. Multiplying the inequality in Lemma \ref{lem:one-comp} for $h_\varepsilon$ by
$t_\varepsilon^2$ and adding it to the inequality for
$f_\varepsilon$ gives

\[
0\ge P_\varepsilon+6\int_M\left(|\nabla f_\varepsilon|^2+t_\varepsilon^2|\nabla h_\varepsilon|^2\right)\dv,
\]
where
\begin{eqnarray*}
P_\varepsilon&=&\int_Mu^2\left(u^2+\varepsilon\right)^{-2/3}\left(S-2\sqrt6u\right)\dv \nonumber\\&&+t_\varepsilon^2\int_Mv^2\left(v^2+\varepsilon\right)^{-2/3}\left(S-2\sqrt6v\right)\dv.
\end{eqnarray*}
The identity
\[
6\left(|\nabla f_\varepsilon|^2+t_\varepsilon^2|\nabla h_\varepsilon|^2\right)
=3|\nabla z_\varepsilon|^2+3|\nabla(f_\varepsilon+t_\varepsilon h_\varepsilon)|^2
\]
retains both gradient terms. Since $u,v,S$ are bounded and
$$0\le u^2(u^2+\varepsilon)^{-2/3}\le u^{2/3},$$ Lemma~\ref{lem:one-comp} gives uniform $H^1$ bounds for $f_\varepsilon$ and $h_\varepsilon.$ They converge uniformly to $f,\,h$, respectively, and $t_\varepsilon\to t$. Thus $f,h\in H^1(M)$ and the gradients converge weakly along a subsequence. Therefore, dominated convergence for $P_\varepsilon$ and weak lower semicontinuity yield
\begin{align*}
0\ge{}&\int_M\left[\left(S-2\sqrt6u\right)f^2+t^2\left(S-2\sqrt6v\right)h^2\right]\dv\\
&+3\int_M|\nabla(f-th)|^2\dv+3\int_M|\nabla(f+th)|^2\dv.
\end{align*}
Adding and subtracting $3\lambda_1\int_M \left(f-th\right)^2\dv$ gives~\eqref{eq:balanced-remainders}. Since $$\int_M(f-th)\dv=0,$$ Poincar\'e's inequality proves the nonnegativity assertions.
\end{proof}

\begin{remark}\label{rem:exponent}
The proof of~\eqref{eq:balanced} uses no description of the zero sets of $W^\pm$. For a common power $u^\alpha,v^\alpha$ with $\alpha> 1/6$, the same calculation gives the spectral coefficient $c(\alpha)\lambda_1$, where $c(\alpha)=2/\alpha-1/(3\alpha^2)$. Its maximum is $3$, attained at $\alpha=1/3$. This is optimality within this common-power balancing argument, not a claim of optimality among all test functions.
\end{remark}

The balanced inequality gives a strict matrix
criterion for half-conformal flatness, which will be used in the
proof of Proposition~\ref{thm:main}.

\begin{proposition}\label{prop:matrix}
Let $(M^4,g)$ be a closed, connected, oriented four-dimensional Riemannian manifold with $\delta W=0$. If $\mathcal{H}\ge0$ everywhere and $\mathcal{H}>0$ wherever $uv>0$, then $W^+\equiv0$ or $W^-\equiv0$.
\end{proposition}

\begin{proof}
Suppose, to the contrary, that neither Weyl component vanishes
identically, and let $t$ be as in Proposition~\ref{prop:balanced}. Then, by assumption, $Q\ge0$, and $Q>0$ where $uv>0$. Since $\mathcal{H}$ is positive semidefinite and its off-diagonal entry is nonzero, both diagonal entries are strictly positive. Thus $Q>0$ also at a point where exactly one of $u,v$ is nonzero. Hence $Q>0$ on the nonempty open set $\{u+v>0\}$, so $\int_{M} Q \dv >0$, contradicting~\eqref{eq:balanced-remainders}.
\end{proof}

The oscillation bound controls the sum of the Weyl norms while leaving their product in the determinant.

\begin{lemma}\label{lem:tr-det}
Assume $S>0$. Then we have:
\begin{equation}
\label{eq:trace-osc}
 \tr \mathcal{H} \ge 2\left(S+3\lam\right)-8d,
 \end{equation}
 \begin{equation}
 \label{eq:det-osc}
 \det \mathcal{H} \ge S\left(S+6\lam\right)-8a\,d+24uv=24a\,k_1-S^2+24uv+8a\,(k_2-k_1).
\end{equation}
\end{lemma}
\begin{proof}
By Lemma~\ref{lem:norms}, one sees that $$2\sqrt6(u+v)\le8d,$$ which proves~\eqref{eq:trace-osc}. 

Next, as $a>0$ and $a^2-9\lam^2=S(S+6\lam)$, one deduces that
\begin{eqnarray*}
 \det \mathcal{H}&=&a^2-2\sqrt6\,a(u+v)+24uv-9\lam^2\nonumber\\&\ge& S\left(S+6\lam\right)-8ad+24uv.
\end{eqnarray*}
The last identity in (\ref{eq:det-osc}) then follows from $k_1+k_2+k_3=S/4$.
\end{proof}

We note that nonnegativity of $\det \mathcal{H}$ does not distinguish positive from negative semidefiniteness. The following lemma shows that the sign of the trace can be read at one point.

\begin{lemma}\label{lem:trace-sign}
If $\det \mathcal{H}\ge0$ on $M$ and $\tr \mathcal{H}(p)\ge0$ at some point $p$, then $\tr \mathcal{H}>0$ and $\mathcal{H}\ge0$ on $M$.
\end{lemma}
\begin{proof}
We first notice that 
\begin{equation}
\label{eqLemma12}
    \left(\tr \mathcal{H}\right)^2=\left(\mathcal{H}_{11}-\mathcal{H}_{22}\right)^2+4\det \mathcal{H}+36\lam^2\ge36\lam^2>0.
\end{equation} Hence the continuous function $\tr \mathcal{H}$ never vanishes on the connected manifold $M$, and it is positive because $\tr \mathcal{H}(p)\ge0$. A symmetric $2\times2$ matrix with nonnegative determinant and positive trace is positive semidefinite.
\end{proof}

For comparison with Theorem~\ref{thm:class}, consider the following
oscillation conditions, with $0\le\theta\le1$:
\begin{equation*}\tag{O1}\label{eq:osc-H1}
K^\perp_{\max}-K^\perp_{\min}
\le \frac{S(S+6\lambda_1)+24\theta|W^+||W^-|}{8(S+3\lambda_1)}
\quad\text{on }M,
\end{equation*}
and
\begin{equation*}\tag{O2}\label{eq:osc-H2}
(K^\perp_{\max}-K^\perp_{\min})(p)
\le\frac{S(p)+3\lambda_1}{4}
\quad\text{for some }p\in M.
\end{equation*}

We next show that conditions~\eqref{eq:osc-H1}
and~\eqref{eq:osc-H2} imply half-conformal flatness
in the strict parameter range $0\leq\theta<1$.
The full classification, including the endpoint $\theta=1$,
follows from Theorem~\ref{thm:class};
see Remark~\ref{rem:sharp-comparison}.

\begin{proposition}\label{thm:main}
Let $(M^4,g)$ be a closed, connected, oriented four-dimensional Riemannian manifold with $\delta W=0$ and positive scalar curvature. Assume~\eqref{eq:osc-H1} and~\eqref{eq:osc-H2} for some constant $0\le\theta<1$. Then $g$ is half-conformally flat, that is, $W^+\equiv0$ or $W^-\equiv0$.
\end{proposition}

\begin{proof}
Condition~\eqref{eq:osc-H1} is equivalent to 

$$S\left(S+6\lam\right)-8ad+24uv\ge24\left(1-\theta\right)uv.$$ 
This, combined with~\eqref{eq:det-osc}, yields
\[
\det\mathcal H\ge24(1-\theta)uv\ge0
\qquad\text{on }M.
\]
By~\eqref{eq:trace-osc} and~\eqref{eq:osc-H2}, one sees that 
\[
\tr\mathcal H(p)
\ge2\bigl(S(p)+3\lam\bigr)-8d(p)\ge0.
\] Since $M$ is connected, Lemma~\ref{lem:trace-sign} implies $\mathcal{H}\ge0$ on $M.$ Moreover, taking into account that $\theta<1,$ we have $\det\mathcal H\ge24(1-\theta)uv>0$ wherever
$uv>0.$ As $\mathcal H\geq 0,$ it is positive definite on this set. Proposition~\ref{prop:matrix} then completes the proof.
\end{proof}

\begin{remark}
\label{rem:H1-H2}
Since $k_1+k_2+k_3=S/4$ and $d=k_3-k_1$, we have
\[
\frac{2k_1+k_2}{3}=\frac{S}{12}-\frac d3.
\]
Consequently, \eqref{eq:osc-H1} is equivalent to
\begin{equation}\label{eq:weighted-pinching}
\frac{2k_1+k_2}{3}
\ge \frac{S^2-24\theta uv}{24(S+3\lambda_1)}.
\end{equation}
Thus the oscillation formulation replaces the minimum
$k_1=K^\perp_{\min}$ by a weighted average that retains
the middle-curvature gap. Taking into account that $k_2\ge k_1$,
condition~\eqref{eq:old-pinching} implies
\eqref{eq:osc-H1} for every $\theta\in[0,1]$.

Condition~\eqref{eq:osc-H2} serves only to select the
positive-trace branch of the matrix field $\mathcal{H}$. Indeed, at a point where $k_1(p)\ge-\lambda_1/4,$
one sees that
\[
d+(k_2-k_1)=\frac S4-3k_1
\quad\Longrightarrow\quad
8d\le 2S-24k_1\le 2(S+3\lambda_1).
\] In particular,
\eqref{eq:old-pinching} implies \eqref{eq:osc-H2}
everywhere. Alternatively, under \eqref{eq:osc-H1},
condition~\eqref{eq:osc-H2} holds at any point where
\[
24\theta uv\le S^2+6S\lambda_1+18\lambda_1^2,
\]
as follows by comparing the right-hand side of
\eqref{eq:osc-H1} with $(S+3\lambda_1)/4$.
Hence \eqref{eq:osc-H2} is automatic when $\theta=0$
or when one Weyl component vanishes somewhere.

A sufficient minimum-curvature condition for
\eqref{eq:osc-H1} is
\begin{equation}\label{eq:minimum-sufficient}
K^\perp_{\min}
\ge \frac{S^2-24\theta uv}{24(S+3\lambda_1)},
\end{equation}
since $(2k_1+k_2)/3\ge k_1$.
If \eqref{eq:minimum-sufficient} and \eqref{eq:osc-H2}
hold with $0\le\theta<1$, Proposition~\ref{thm:main}
gives $uv\equiv0$, so
\eqref{eq:minimum-sufficient} reduces to
\eqref{eq:old-pinching}. For $\theta=0$, this recovers
the known minimum-curvature criterion; compare
\cite[Theorem~1.3]{Ribeiro} and
\cite[Theorem~1.2(3)]{CaoTran2}.
\end{remark}

Examples \ref{ex:mixed} and \ref{ex:middle} below concern algebraic curvature tensors at a point. 
\begin{example}\label{ex:mixed}
Take an algebraic curvature tensor with $S=12$, $\mathcal B=0$ and $W^+=W^-=\mathrm{diag}\left(-4/5,\,-4/5,\,8/5\right)$, and use the comparison parameter $\lambda=4$ in the pinching expressions. Then $k_1=1/5$ and $uv=96/25$. The threshold in~\eqref{eq:old-pinching} is $1/4>k_1$, whereas for $\theta=1/2$ the threshold in~\eqref{eq:minimum-sufficient} is 
\begin{equation*}
    \frac14-\frac{(1/2)(96/25)}{24}=\frac{17}{100}<k_1.
\end{equation*} Moreover, $K^\perp_{\max}=k_3=13/5$ and $w_3^\pm=8/5$, so (\ref{eq:H1sharp}) fails for $\theta=0$, since $5/2<13/5$, but holds for $\theta=1/2$, since $
(720+1152/25)/288
=133/50
>13/5.$
\end{example}

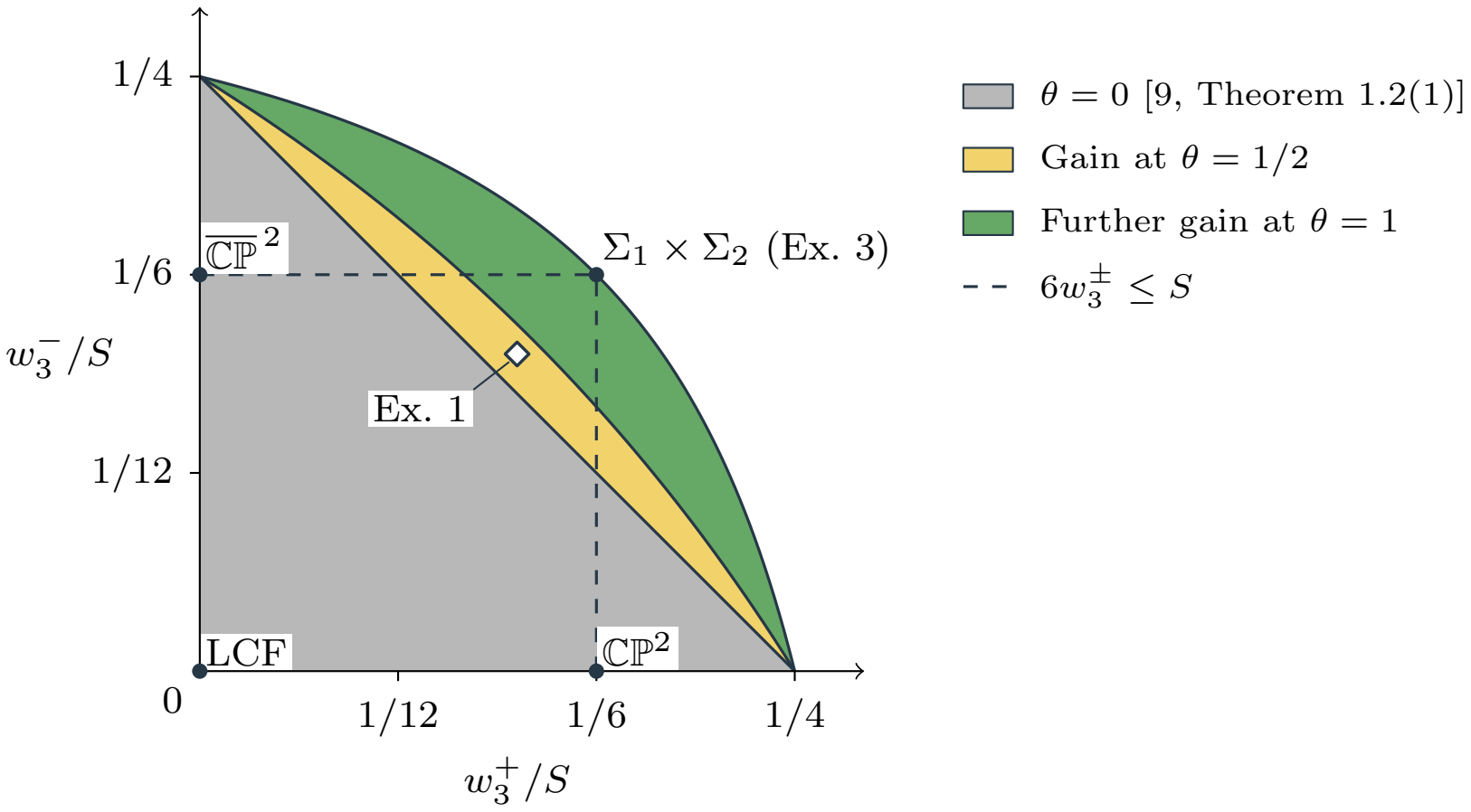
\begin{figure}[!htbp]
\centering
\definecolor{pinchGray}{HTML}{B8B8B8}
\definecolor{pinchYellow}{HTML}{F2D36B}
\definecolor{pinchBlue}{HTML}{66A866}
\definecolor{pinchInk}{HTML}{263746}

\begin{tikzpicture}[
  x=1.45cm,
  y=1.45cm,
  font=\footnotesize,
  line join=round,
  model label/.style={fill=white,inner sep=1pt},
  square edge/.style={draw=pinchInk,dashed,semithick}
]
  % Drawing coordinates are (12x,12y),
  % where x=w_3^+/S and y=w_3^-/S.

  % Draw the largest region first so that only the gains remain visible.

  \foreach \param/\band in {1/pinchBlue,0.5/pinchYellow,0/pinchGray}{
  %\foreach \param/\band in {1/pinchGold,0.5/pinchTeal,0/pinchBlue}{
    \fill[\band]
      (0,0) -- (0,3)
      -- plot[domain=0:3,samples=121,variable=\t]
         ({\t},{(3-\t)/(1-\param*\t/4)})
      -- cycle;
  }

  % Dark boundaries separate the bands, including in grayscale.
  \foreach \param in {0,0.5,1}{
    \draw[pinchInk,semithick]
      plot[domain=0:3,samples=121,variable=\t]
        ({\t},{(3-\t)/(1-\param*\t/4)});
  }

  % Nonnegative isotropic curvature: 6w_3^+ <= S and 6w_3^- <= S.
  \draw[square edge] (0,2)--(2,2)--(2,0);

  % Axes, ticks, and horizontal axis titles.
  \draw[->] (0,0)--(3.35,0);
  \draw[->] (0,0)--(0,3.35);
  \foreach \i/\v in {1/{1/12},2/{1/6},3/{1/4}}{
    \draw (\i,0)--++(0,-.05) node[below] {$\v$};
    \draw (0,\i)--++(-.05,0) node[left] {$\v$};
  }
  \node[below left] at (0,0) {$0$};
  \node at (1.6,-.55) {$w_3^+/S$};
  \node[anchor=east] at (-.35,1.6) {$w_3^-/S$};

  % Geometric models.
  \node[above right,model label] at (0,0) {LCF};
  \node[above right,model label] at (2,0) {$\mathbb{CP}^2$};
  \node[above right,model label] at (0,2)
    {$\overline{\mathbb{CP}}^{\,2}$};
  \  \node[above right,model label] at (2,2) {$\Sigma_1\times\Sigma_2$ (Ex.~\ref{prop:endpoint})};
  \foreach \p in {(0,0),(2,0),(0,2),(2,2)}{
    \fill[pinchInk] \p circle[radius=1.6pt];
  }

  % Algebraic example at (x,y)=(2/15,2/15).
  \node[anchor=north east,model label] (ex) at (1.38,1.42) {Ex.~\ref{ex:mixed}};
  \draw[pinchInk,line width=.4pt] (ex.north east) -- (1.56,1.56);
  \begin{scope}[shift={(1.6,1.6)}]
    \filldraw[draw=pinchInk,fill=white,line width=.65pt]
      (0,.06)--(.06,0)--(0,-.06)--(-.06,0)--cycle;
  \end{scope}

  % Legend.
    \begin{scope}[shift={(3.85,2.9)},font=\scriptsize]
  %\begin{scope}[shift={(3.55,2.9)},font=\scriptsize]
    \foreach \h/\band/\txt in {
  0/pinchGray/{$\theta=0$ \cite[Theorem~1.2(1)]{CaoTran2}},
  -.32/pinchYellow/{Gain at $\theta=1/2$},
  -.64/pinchBlue/{Further gain at $\theta=1$}
}{
      \filldraw[fill=\band,draw=pinchInk,line width=.4pt]
        (0,{\h-.06}) rectangle (.25,{\h+.06});
      \node[right] at (.3,\h) {\txt};
    }
    \draw[square edge] (0,-.96)--(.25,-.96);
    \node[right] at (.3,-.96) {$6w_3^\pm\le S$};
  \end{scope}
\end{tikzpicture}
\caption{Admissible regions for \eqref{eq:H1sharp} when
$\lambda_1/S=1/3$, on the branch selected by \eqref{eq:H2sharp}.
Gray denotes the region for $\theta=0$;
the yellow and green bands
show the successive gains from the mixed Weyl term at $\theta=1/2$
and $\theta=1$. The dashed square is the region of nonnegative isotropic curvature.
}
\label{fig:pinching-regions}
\end{figure}

In Figure~\ref{fig:pinching-regions}, Example~\ref{ex:mixed} corresponds to the point $(2/15,2/15)$, which lies outside the region for $\theta=0$ but inside the region for $\theta=1/2$.

\begin{example}\label{ex:middle}
Consider 
$$S=12, \quad \mathcal B=0,\quad W^+=\mathrm{diag}\left(-\frac35,-\frac35,\frac65\right),\quad W^-=\mathrm{diag}\left(-\frac65,\frac35,\frac35\right)$$ and use the comparison parameter $\lambda=4$ in the pinching expressions. Thus, we have $\left(k_1,k_2,k_3\right)=\left(1/10,\,1,\,19/10\right).$ For $\theta=0$ the threshold is $1/4$, and $$k_1<1/4<2/5=\frac{2k_1+k_2}{3}.$$ Thus~\eqref{eq:weighted-pinching} holds, while~\eqref{eq:old-pinching} fails. Here $K^\perp_{\max}=19/10< 5/2$, so (\ref{eq:H1sharp}) holds with $\theta=0.$
\end{example}

We highlight that the parameter $\lambda$ in the above examples is formal and is not asserted to be the first eigenvalue of a closed metric realizing these data.

\section{Matrix classification and endpoint rigidity}\label{sec:class}

In this section, we prove the classification under
$\mathcal H^\sharp\ge0$ stated in
Theorem~\ref{prop:matrix-classification}. We first establish the
half-conformal alternative in the smooth category and record the
equality conditions for the norm-based matrix. We then retain
the eigenvalue-gap remainder in the balanced inequality. When both
Weyl components are nontrivial, this reduces the spectral matrix to
the norm-based matrix and forces parallelism and the surface-product
alternative, without assuming analyticity of the original metric.

\begin{lemma}\label{lem:smooth-class}
Let $(M^4,g)$ be a connected, oriented, four-dimensional Riemannian manifold with $\delta W=0$ and one Weyl component identically zero. Then $g$ is locally conformally flat or Einstein. If $M$ is also closed and $S>0$, then $g$ is locally conformally flat or homothetically isometric to the Fubini--Study metric on $\CP^2$.
\end{lemma}
\begin{proof}
Reverse orientation if necessary so that $W^-\equiv0$. By Lemma~\ref{lem:codazzi-spectra}, $W^+=0$ on $\{E\ne0\}$. If this set is nonempty, it is open, and Lemma~\ref{lem:uc} implies $W^+\equiv0$. Otherwise $E\equiv0$. In this case $\Ric=\frac{S}{4}g$, and the contracted Bianchi identity gives $\operatorname{div} \Ric=\frac{dS}{2}=\frac{dS}{4}$, so $S$ is constant and $g$ is Einstein.

Suppose now that $M$ is closed and $S>0$. In the Einstein case, Bonnet--Myers makes the universal Riemannian cover compact. The positive self-dual Einstein classification~\cite{Hitchin,FriedrichKurke} identifies this cover, up to scaling, with the round sphere $\Sph^4$ or $\CP^2$ with the Fubini--Study metric. Both have positive sectional curvature, which therefore also holds on $M$. Since $M$ is oriented and even-dimensional, Synge's theorem makes it simply connected. In particular, the round alternative is locally conformally flat. 
\end{proof}

We first extract the equality conditions under $\mathcal H\ge0$.
They will apply after the eigenvalue-gap remainder identifies
$\mathcal H^\sharp$ with $\mathcal H$ in the nontrivial case.

\begin{lemma}\label{lem:balanced-equality}
Under the hypotheses and notation of Proposition~\ref{prop:balanced}, suppose $\mathcal{H}\ge0$ on $M$. Then $u,v>0$ everywhere, $\mathcal{H}\xi=0$, and there is a constant $c>0$ such that
\begin{equation}\label{eq:balanced-equality}
f+th=c,\qquad -\Delta(f-th)=\lambda_1(f-th).
\end{equation}
The second equation is initially understood in the weak sense; elliptic regularity then yields a smooth solution.
\end{lemma}
\begin{proof}
Since $\mathcal H\ge0$, we have $Q\ge0$ on $M$. Hence all three terms on the
right-hand side of~\eqref{eq:balanced-remainders} are nonnegative, and since their
sum is nonpositive, each of them vanishes. We examine them in turn.

First, $Q$ is continuous and nonnegative with $\int_M Q\,dV_g=0$, so $Q=0$ on $M$.
Moreover, since $\mathcal H$ is positive semidefinite, $\langle\mathcal H\xi,\xi\rangle=0$
implies $\mathcal H\xi=0$.

Second, $\nabla(f+th)=0$ almost everywhere, so connectedness
and continuity imply that $(f+th)$ is a constant $c$. This constant is positive, because $f,h\ge0$, $t>0$, and neither $f$ nor $h$
vanishes identically.

Third, the mean-zero function $(f-th)$ attains equality in~\eqref{eq:poincare}. By the
equality characterization following~\eqref{eq:poincare}, it satisfies
$$-\Delta(f-th)=\lambda_1(f-th)$$ weakly, possibly with $(f-th)\equiv0$. Elliptic
regularity makes $(f-th)$ smooth, and hence
\[
f=\frac12\bigl(c+(f-th)\bigr)\qquad\text{and}\qquad
h=\frac1{2t}\bigl(c-(f-th)\bigr)
\]
are smooth as well.

Finally, suppose that $f(p)=0$ for some $p\in M$. Since $t\lambda_1>0$, the first
row of $\mathcal H\xi=0$ gives $h(p)=0$, and consequently $(f+th)(p)=0$,
contradicting $c>0$. Using the second row, the same argument shows that $h$ never
vanishes. Therefore, $u,v>0$ everywhere, which completes the proof.
\end{proof}

Recall the matrix field $\mathcal H^\sharp$ from (\ref{eq:Hsharp-intro}); with $a=S+3\lambda_1$, it reads
\begin{equation}\label{eq:Hsharp}
\mathcal H^\sharp=
\begin{pmatrix}
a-6w_3^+ & -3\lambda_1\\[4pt]
-3\lambda_1 & a-6w_3^-
\end{pmatrix}.
\end{equation}
Since $6w_3^\pm\le 2\sqrt6\,|W^\pm|$, the difference $\mathcal H^\sharp-\mathcal H$
is diagonal with nonnegative entries; in particular,
$\mathcal H\ge0$ implies $\mathcal H^\sharp\ge0$. By \eqref{eq:k-eigen}, we have
$$6(w_3^++w_3^-)=12K^\perp_{\max}-S\qquad\hbox{and}\qquad a^2-9\lambda_1^2=S(S+6\lambda_1).$$
From this, it follows that
\begin{equation}\label{eq:Hsharp-trdet}
\begin{aligned}
\operatorname{tr}\mathcal H^\sharp&=3S+6\lambda_1-12K^\perp_{\max},\\
\det\mathcal H^\sharp&=S(2S+9\lambda_1)-12(S+3\lambda_1)K^\perp_{\max}
+36\,w_3^+w_3^- .
\end{aligned}
\end{equation}
These identities translate the spectral matrix condition into an upper bound for maximum biorthogonal curvature.
 
\begin{proposition}\label{prop:balanced-sharp}
Under the hypotheses and notation of Proposition~\ref{prop:balanced}, set
$Q^\sharp=\langle\mathcal H^\sharp\xi,\xi\rangle$. Then 
\begin{equation}\label{eq:balanced-sharp}
\begin{aligned}
0\ \ge\ &\int_M Q^\sharp\dv+3\int_M|\nabla(f+th)|^2\dv\\
&+3\left\{\int_M|\nabla(f-th)|^2\dv-\lambda_1\int_M(f-th)^2\dv\right\}\\
&+12\int_{\{u>0\}}\frac{w_3^+(w_2^+-w_1^+)^2}{u^{4/3}}\dv
+12\,t^2\int_{\{v>0\}}\frac{w_3^-(w_2^--w_1^-)^2}{v^{4/3}}\dv ,
\end{aligned}
\end{equation}
and all terms except the first are nonnegative.
\end{proposition}

\begin{proof}
As in the proof of Proposition \ref{prop:balanced}, we set
\begin{equation*}
D^\pm=12w_3^\pm\left(w_2^\pm-w_1^\pm\right)^2\ge0,
\quad
f_\varepsilon=(u^2+\varepsilon)^{1/6}
\quad \hbox{and}\quad
h_\varepsilon=(v^2+\varepsilon)^{1/6}.
\end{equation*}
We first derive the regularized inequality for $u=|W^+|$.
Considering $w=u^2$, inequality~(\ref{eq:refined-weitz}) gives, almost everywhere,
\[
\Delta w\ge
\frac{10}{3}|\nabla u|^2+w\left(S-6w_3^+\right)+D^+.
\]
Since $w$ is smooth, $\varepsilon>0$ and
$|\nabla w|^2=4w|\nabla u|^2$, one deduces that
\begin{eqnarray}
\label{eqlprofle21}
\Delta(w+\varepsilon)^{1/3}
&=&\frac13(w+\varepsilon)^{-2/3}\Delta w
  -\frac29(w+\varepsilon)^{-5/3}|\nabla w|^2\nonumber\\
&\ge &
  \frac13(w+\varepsilon)^{-2/3}
  \left(w(S-6w_3^+)+D^+\right)\nonumber\\
&&\quad+
  \left[
  \frac{10}{9}(w+\varepsilon)^{-2/3}
  -\frac89w(w+\varepsilon)^{-5/3}
  \right]|\nabla u|^2\nonumber\\
&=&
  \frac13(w+\varepsilon)^{-2/3}
  \left(w(S-6w_3^+)+D^+\right)
  \nonumber\\&&+\frac{2w+10\varepsilon}{9}
   (w+\varepsilon)^{-5/3}|\nabla u|^2.
\end{eqnarray}
Moreover, we have
\[
|\nabla f_\varepsilon|^2
=\frac1{36}(w+\varepsilon)^{-5/3}|\nabla w|^2
=\frac19w(w+\varepsilon)^{-5/3}|\nabla u|^2.
\]
Integrating (\ref{eqlprofle21}) over $M$, multiplying by
three, and discarding the nonnegative term $$\frac{10\varepsilon}{3}\int_M \left(w+\varepsilon\right)^{-5/3}|\nabla u|^2\,dV_g,$$ one obtains that
\begin{equation}\label{eqkeypropbal}
\begin{aligned}
0\ \ge\ {}&\int_M u^2(u^2+\varepsilon)^{-2/3}\bigl(S-6w_3^+\bigr)\dv
+6\int_M|\nabla f_\varepsilon|^2\dv\\
&+\int_M(u^2+\varepsilon)^{-2/3}D^+\dv .
\end{aligned}
\end{equation}
The same argument applies to $v$, with $h_\varepsilon$ and
$D^-$.

On the
compact manifold $M$, the absolute value of the first integrand is bounded by
$Cu^{2/3}$, where $C$ is independent of $\varepsilon$. Moreover, $0\le D^+\le Cu^3$,
because the absolute value of each eigenvalue of $W^+$ is at most $u$. Consequently,
\[
0\le (u^2+\varepsilon)^{-2/3}D^+\le Cu^{5/3}.
\]
Thus both terms converge by dominated convergence. Moreover, the limiting function
$u^{-4/3}D^+$ is defined to be zero on $\{u=0\}$ and is continuous there. The same
argument applies to $v$. Since the terms involving $D^\pm$ are nonnegative,
\eqref{eqkeypropbal} and its analogue for $v$ give the same uniform $H^1$ bounds for
$f_\varepsilon$ and $h_\varepsilon$ as in Proposition~\ref{prop:balanced}.

Next, consider
\[
t_\varepsilon=\frac{\int_M f_\varepsilon\dv}{\int_M h_\varepsilon\dv}.
\]
Multiplying the analogue of \eqref{eqkeypropbal} for $v$ by $t_\varepsilon^2$ and
adding it to \eqref{eqkeypropbal}, we deduce
\[
0\ \ge\ P^\sharp_\varepsilon
+6\int_M\left(|\nabla f_\varepsilon|^2+t_\varepsilon^2|\nabla h_\varepsilon|^2\right)\dv
+R_\varepsilon,
\]
where $P^\sharp_\varepsilon$ and $R_\varepsilon$ are given by
\[
\begin{aligned}
P^\sharp_\varepsilon&=\int_M u^2(u^2+\varepsilon)^{-2/3}\bigl(S-6w_3^+\bigr)\dv
+t_\varepsilon^2\int_M v^2(v^2+\varepsilon)^{-2/3}\bigl(S-6w_3^-\bigr)\dv,\\
R_\varepsilon&=\int_M(u^2+\varepsilon)^{-2/3}D^+\dv
+t_\varepsilon^2\int_M(v^2+\varepsilon)^{-2/3}D^-\dv .
\end{aligned}
\]
Since $t_\varepsilon\to t$, weak lower semicontinuity of the gradient terms and the
preceding dominated-convergence arguments yield

\begin{eqnarray}
\label{eqkheuh9910}
0& \ge &\int_M\bigl((S-6w_3^+)f^2+t^2(S-6w_3^-)h^2\bigr)\dv
+6\int_M\bigl(|\nabla f|^2+t^2|\nabla h|^2\bigr)\dv\nonumber\\
&&+12\int_{\{u>0\}}\frac{w_3^+(w_2^+-w_1^+)^2}{u^{4/3}}\dv
+12t^2\int_{\{v>0\}}\frac{w_3^-(w_2^--w_1^-)^2}{v^{4/3}}\dv.
\end{eqnarray}
Plugging
\begin{equation*}
6\bigl(|\nabla f|^2+t^2|\nabla h|^2\bigr)=3|\nabla(f+th)|^2+3|\nabla(f-th)|^2,
\end{equation*} into (\ref{eqkheuh9910}), and adding and subtracting $$3\lambda_1\int_M(f-th)^2\dv,$$ we deduce~\eqref{eq:balanced-sharp}.

Finally, since $\int_M(f-th)\dv=0$, the Poincar\'e inequality proves the stated
nonnegativity.
\end{proof}

We now establish the main result of this section. 
 
\begin{theorem}\label{prop:matrix-classification}
Let $(M^4,\,g)$ be a closed, connected, oriented four-dimensional Riemannian manifold with $\delta W=0$. Suppose that $\mathcal H^\sharp\geq0$ on $M$. Then one of the following assertions holds:
\begin{enumerate}
\item[(i)] $g$ is locally conformally flat and $S\geq0$;
\item[(ii)] $(M^4,\,g)$ is homothetically isometric to $\CP^2$ with the Fubini--Study metric;
\item[(iii)] the universal Riemannian cover is a product of complete simply connected surfaces of constant curvatures $c_1,c_2$ with $c_1+c_2>0$.
\end{enumerate}
In alternative~\textup{(iii)}, both Weyl tensors are nonzero and parallel,
\[
S=2(c_1+c_2),\,\,
|W^+|=|W^-|=\frac{S}{2\sqrt6},\,\,
K^\perp_{\min}=k_2=0,\,\, K^\perp_{\max}=\frac S4,\,\, w_{3}^{\pm} = \frac{S}{6}
\]
and
\[
\mathcal H^\sharp=\mathcal{H}
=3\lambda_1\begin{pmatrix}1&-1\\-1&1\end{pmatrix}
\]
everywhere. In particular, if $\mathcal H^\sharp$ is positive definite at one point, only alternatives~\textup{(i)}--\textup{(ii)} are possible. 
\end{theorem}

\begin{remark}
Theorem~\ref{prop:matrix-classification} should be compared with
\cite[Theorem~4.2]{MicallefWang}; see also \cite[Theorem~5.3]{Tran}. On a closed manifold, the hypothesis $6w_3^+\le S$, together with $\delta W^+=0$, implies that $W^+$ is parallel; this condition does not involve $\lambda_1.$

The matrix condition here couples the largest eigenvalues of the
two Weyl components through $\lambda_1$. At the pointwise algebraic
level, it need not imply $6w_3^\pm\le S$; under the global hypotheses
of Theorem~\ref{prop:matrix-classification}, these inequalities
follow from the classification.
\end{remark}

\begin{proof}[{\bf Proof of Theorem \ref{prop:matrix-classification}}]
Evaluating the quadratic form of $\mathcal H^\sharp$ on $(1,1)^T$ gives
\begin{equation}
\label{eqkhk111871}
S\geq3\left(w_3^++w_3^-\right)\geq0.
\end{equation}
If one Weyl component vanishes identically, Lemma~\ref{lem:smooth-class}
shows that $g$ is locally conformally flat or Einstein. In the latter
case, if $W\not\equiv0$, then (\ref{eqkhk111871}) gives $S>0$ at any
point where $W\ne0$. Since $S$ is constant, the second part of
Lemma~\ref{lem:smooth-class} gives alternative~\textup{(ii)}.

Suppose henceforth that both components
are nontrivial. By using that $\mathcal H^\sharp\ge0$, every term on the
right-hand side of~\eqref{eq:balanced-sharp} is nonnegative and
therefore vanishes. In particular, by continuity, 
\[
w_3^\pm \left(w_2^\pm-w_1^\pm\right)^2=0
\qquad\text{on }\{W^\pm\ne0\}.
\]
On this set $w_3^\pm>0$, and consequently, $w_1^\pm=w_2^\pm$.
Lemma~\ref{lem:refined-det} gives
$6w_3^\pm=2\sqrt6\,|W^\pm|$ there; both sides vanish on the
zero set. Therefore,
\begin{equation*}
\mathcal H^\sharp=\mathcal H\ge0\qquad\text{on }M.
\end{equation*}

In order to proceed, set $x=f$ and $y=th$. By Lemma~\ref{lem:balanced-equality}, $x,y>0$,
$x+y=c$ for some constant $c>0$, and $\mathcal H\xi=0$, where
$\xi=(x,y)^T$. Since $u=x^3$ and $v=y^3/t^3$, dividing the two rows
of $\mathcal H\xi=0$ by $x$ and $y$, respectively, yields
\begin{equation*}
S+3\lambda_1
=2\sqrt6\,x^3+3\lambda_1\frac{y}{x}
=2\sqrt6\,\frac{y^3}{t^3}+3\lambda_1\frac{x}{y}.
\end{equation*}
Rearranging  the last two expressions, one obtains that
\begin{equation*}
 2\sqrt6\left(x^3-\frac{y^3}{t^3}\right)=3\lambda_1\left(\frac{x}{y}-\frac{y}{x}\right)=3\lambda_1\frac{x^2-y^2}{xy}.
\end{equation*} Multiplying by $xy>0$ gives
\begin{equation*}
2\sqrt6\,xy\left(x^3-\frac{y^3}{t^3}\right)
=3\lambda_1\left(x^2-y^2\right).
\end{equation*}
Substituting $y=c-x$, we see that the left-hand side is a polynomial
of degree five in $x$ with leading coefficient $-2\sqrt6(1+t^{-3})\ne0$,
whereas the right-hand side is linear in $x$. Thus $x(M)$ lies in the
finite set of real roots of a fixed nonzero polynomial. Since $M$ is
connected, $x$ and $y$ are constant. So, the balancing condition
$\int_M(x-y)\dv=0$ implies $x=y$. Substituting this into $\mathcal H\xi=0$
yields
\begin{equation}\label{eq:endpoint-norms}
|W^+|=|W^-|=\frac{S}{2\sqrt6}.
\end{equation}
In particular, $S$ is a positive constant. Equations~\eqref{eq:weitzenbock} and~\eqref{eq:det-bound} then imply
\begin{equation*}
0=2|\nabla W^\pm|^2+S|W^\pm|^2-36\det W^\pm
\ge2|\nabla W^\pm|^2.
\end{equation*}
Hence $\nabla W^\pm=0$, and equality holds in the determinant estimate. By Lemma~\ref{lem:determinant} and~\eqref{eq:endpoint-norms}, the ordered spectra of both components are $(-S/12,-S/12,S/6).$

We now show that the universal cover splits isometrically.
Since $W^\pm$ are parallel, the eigenlines corresponding to their
simple eigenvalues are parallel line subbundles of $\Lambda^\pm$.
On the simply connected universal cover, each of these line bundles
admits a global parallel unit section $\omega_\pm$, because any two
local parallel unit sections differ only by a sign. The forms $\sqrt2\,\omega_\pm$ define parallel orthogonal complex structures $J_\pm$, with opposite orientations, and the self-dual and anti-self-dual skew endomorphisms commute. Hence $P=J_+J_-$ is parallel and symmetric, and $P^2=\Id$. Its $+1$ and $-1$ eigenspaces are $J_+$-invariant. Thereby, neither can have rank zero, since $P=\pm\Id$ would imply $J_-=\mp J_+$, giving the same orientation in real dimension four. Thus both eigendistributions have rank two.

The universal cover is complete, so the de Rham theorem gives an isometric pro\-duct of complete simply connected surfaces. If their Gauss curvatures are initially denoted by $c_1(x)$ and $c_2(y)$, the scalar curvature identity is
\[
S=2\bigl(c_1(x)+c_2(y)\bigr).
\]
Holding one variable fixed shows that each curvature is constant; their sum is $S/2>0$. Thus, formula~\eqref{eq:k-eigen} gives $k_1=k_2=0$ and $k_3=S/4$, while~\eqref{eq:endpoint-norms} gives the asserted matrix. Since $\mathcal H^\sharp=\mathcal H$, this matrix has rank one everywhere, proving the final assertion.
\end{proof}

\begin{remark}\label{rem:norm-matrix}
Since $\mathcal H^\sharp\ge\mathcal H$, the classification in
Theorem~\ref{prop:matrix-classification} also holds under
$\mathcal H\ge0$. For reference, this sufficient condition is
equivalent to
\[
S+3\lambda_1-2\sqrt6\,|W^\pm|\ge0
\]
and
\[
\left(S+3\lambda_1-2\sqrt6\,|W^+|\right)
\left(S+3\lambda_1-2\sqrt6\,|W^-|\right)
\ge9\lambda_1^2.
\]
The matrix theorem requires no oscillation bound or choice of
$\theta$. These enter only when translating biorthogonal pinching
into positive semidefiniteness. As its proof uses only continuity and the nonzero off-diagonal entry
$-3\lambda_1$, Lemma~\ref{lem:trace-sign} also holds for $\mathcal H^\sharp$.
\end{remark}

\section{Biorthogonal pinching and applications}\label{secProofThm3}

In this section, we shall prove Theorem~\ref{thm:class} by using the spectral matrix classification of Section \ref{sec:class}, record its endpoint models and its relation to the oscillation criteria, prove Corollary~\ref{cor:positive-ricci}, and conclude with a compactness improvement of the Einstein bound (Proposition \ref{prop:einstein-gap}).

\begin{proof}[{\bf Proof of Theorem~\ref{thm:class}}]
By \eqref{eq:Hsharp-trdet} and \eqref{eq:H1sharp}, one sees that
\begin{equation}
\label{eqdetabv112}
 \det\mathcal H^\sharp
 \ge 36(1-\theta)\,w_3^+w_3^-\ge0
 \qquad\text{on }M.
\end{equation}
At the point $p$ in \eqref{eq:H2sharp}, we also have
\[
 \tr\mathcal H^\sharp(p)
 =3S(p)+6\lambda_1-12K^\perp_{\max}(p)
 \ge 6\lambda_1>0.
\]
Lemma~\ref{lem:trace-sign}, applied as in
Remark~\ref{rem:norm-matrix}, therefore gives
$\mathcal H^\sharp\ge0$ on $M$. We now consider the three
geometric cases in Theorem~\ref{prop:matrix-classification}.

Suppose first that $g$ is locally conformally flat. Since $W=0$,
the curvature decomposition gives
\[
 R_{1313}+R_{1414}+R_{2323}+R_{2424}-2R_{1234}
 =\frac S3>0
\]
for every orthonormal four-frame. Thus $g$ has positive isotropic curvature. Since $M$ is closed
and oriented, the classification of Chen--Tang--Zhu~\cite{ChenTangZhu}
implies that $M$ is diffeomorphic either to $\mathbb S^4$ or to
a connected sum of one or more compact orientable quotients of
the standard product $\mathbb R\times\mathbb S^3$. In the first
case, $M$ is simply connected and $g$ is locally conformally flat,
so Kuiper's theorem~\cite{Kuiper} gives a conformal diffeomorphism to the round sphere $\mathbb S^4$, which proves
alternative~\textup{(i)}. The second case gives
alternative~\textup{(ii)} directly.

The Fubini--Study case of Theorem~\ref{prop:matrix-classification}
gives alternative~\textup{(iii)} directly. In the pro\-duct case,
the same theorem gives $S=2(c_1+c_2)>0$,
$w_3^+=w_3^-=S/6$, and $\det\mathcal H^\sharp=0$.
Since $w_3^+w_3^->0$, the determinant inequality (\ref{eqdetabv112}) forces
$\theta=1$. Both Weyl components have spectrum
$(-S/12,-S/12,S/6)$, and hence
$$|W^+|=|W^-|=\frac{S}{2\sqrt6}.$$
Substituting the smallest and largest eigenvalues into the
biorthogonal curvature identities (\ref{eq:k-eigen}) gives
\[
 K^\perp_{\min}
 =\frac S{12}+\frac12\left(w_1^++w_1^-\right)=0
 \qquad\hbox{and}\qquad
 K^\perp_{\max}
 =\frac S{12}+\frac12\left(w_3^++w_3^-\right)=\frac S4.
\]
This proves alternative~\textup{(iv)} and excludes it whenever
$K^\perp_{\min}>0$ at some point.

Finally, if $\theta=0$, then \eqref{eq:H1sharp} gives
\[
 12\left(S+3\lambda_1\right)K^\perp_{\max}
 \le 2S^2+9S\lambda_1
 < 3S\left(S+3\lambda_1\right),
\]
where the strict inequality follows from $S>0$. Consequently,
$K^\perp_{\max}<S/4$ everywhere, and \eqref{eq:H2sharp}
may be omitted. This completes the proof.
\end{proof}

\begin{remark}
Condition~\eqref{eq:H2sharp} only selects the positive-trace branch. Under
\eqref{eq:H1sharp}, it holds at every point where $36\theta\,w_3^+w_3^-\le S^2$, in
particular where one Weyl component vanishes. More precisely, under~\eqref{eq:H1sharp},
condition~\eqref{eq:H2sharp} is equivalent to 
\begin{equation*}
K^\perp_{\max}(p)\le\frac{S(p)+2\lambda_1}{4}\qquad\text{at some point } p.
\end{equation*}
By \eqref{eq:Hsharp-trdet}, this inequality means $\tr\mathcal H^\sharp(p)\ge0$,
so Lemma~\ref{lem:trace-sign} (see Remark~\ref{rem:norm-matrix}) gives
$\mathcal H^\sharp\ge0$ and $\tr\mathcal H^\sharp>0$ on $M$. Identity~(\ref{eqLemma12})
then yields $\tr\mathcal H^\sharp\ge6\lambda_1$, that is, $K^\perp_{\max}\le S/4$ on $M$. 
\end{remark}

We next describe the endpoint models. 
 
\begin{example}\label{prop:endpoint}
Let $\Sigma_1,\Sigma_2$ be closed oriented surfaces of constant curvatures $c_1,c_2$ with $c_1+c_2>0$. Their product is locally symmetric and satisfies $\delta W=0$. Its scalar curvature is $S=2(c_1+c_2)$, and
\begin{equation*}
(k_1,k_2,k_3)=(0,\,0,\,S/4),\qquad |W^+|=|W^-|=\frac{S}{2\sqrt6}.
\end{equation*}
For $\theta=1$, the right-hand side of~\eqref{eq:H1sharp} is exactly $S/4=K^\perp_{\max}$, and~\eqref{eq:H2sharp} holds with equality. Thus the product alternative cannot be omitted. One factor may have zero or negative curvature. These metrics satisfy the balanced inequality with equality: $t=1$ and
\[
\mathcal H^\sharp=\mathcal{H}=3\lambda_1\begin{pmatrix}1&-1\\-1&1\end{pmatrix}.
\]
\end{example}

\begin{remark}\label{prop:rigid}
Every locally conformally flat metric with $S>0$ satisfies
\eqref{eq:H1sharp}--\eqref{eq:H2sharp} with $\theta=0$, since
$K^\perp_{\max}=S/12$. A Fubini--Study metric has
$K^\perp_{\max}=S/6$ and $w_3^+w_3^-=0$, and also satisfies
both inequalities with $\theta=0$. Thus the classified metrics
are compatible with the hypotheses. The examples in
Section~\ref{sec:proofA} concern weaker pointwise algebraic tests,
not additional global metrics beyond these models.
\end{remark}

The endpoint models explain the strict parameter range.
On each such product, $w_3^+w_3^-=S^2/36$, and the difference
between $K^\perp_{\max}=S/4$ and the right-hand side of
\eqref{eq:H1sharp} is
\[
\frac{(1-\theta)S^2}{12(S+3\lambda_1)}.
\]
Thus these models satisfy~\eqref{eq:H1sharp} with equality exactly
when $\theta=1$, and fail it when $\theta<1$.

\begin{remark}\label{rem:eigenvalue-lower-bound}
Theorem~\ref{thm:class} also applies if, for some constant
$0<\lambda\le\lambda_1$,
\begin{equation}\label{eq:kmax}
\frac{K^\perp_{\min}+k_2}{2}
\ge\frac{S^2}{24(S+3\lambda)}.
\end{equation}
Indeed, $k_1+k_2=S/4-k_3$ makes this equivalent to
$$K^\perp_{\max}\le \frac{S(2S+9\lambda)}{12(S+3\lambda)}.$$
For each fixed $S>0$, the right-hand side is increasing in
$\lambda$, with derivative $$\frac{S^2}{4(S+3\lambda)^2}>0.$$
Thus~\eqref{eq:H1sharp} holds with $\theta=0$, and \eqref{eq:H2sharp} is automatic. The metric is therefore locally conformally
flat, with the topology stated in Theorem~\ref{thm:class}, or
homothetically isometric to $\mathbb{CP}^2$ with the Fubini--Study metric.
\end{remark}

\begin{remark}\label{rem:sharp-comparison}
Under the remaining hypotheses of Theorem~\ref{thm:class},
the oscillation conditions~\eqref{eq:osc-H1}
and~\eqref{eq:osc-H2} imply
\eqref{eq:H1sharp} and~\eqref{eq:H2sharp}
for the same value of $\theta\in[0,1]$.
Indeed, Lemmas~\ref{lem:tr-det} and~\ref{lem:trace-sign} give
$\mathcal H\ge0$ and $\det\mathcal H\ge24(1-\theta)uv$.
Write $$\mathcal H^\sharp-\mathcal H=\operatorname{diag}(\delta_+,\delta_-),$$
where $\delta_\pm\ge0$. Since the diagonal entries of $\mathcal H$
are nonnegative, we have
\[
\begin{aligned}
\det\mathcal H^\sharp
&=\det\mathcal H+\delta_+\mathcal H_{22}
+\delta_-\mathcal H_{11}+\delta_+\delta_-\\
&\ge24(1-\theta)uv
\\&\ge36(1-\theta)w_3^+w_3^-.
\end{aligned}
\]
The last inequality follows from
$$u\ge\sqrt{3/2}\,w_3^+ \qquad \hbox{and} \qquad v\ge\sqrt{3/2}\,w_3^-.$$
By~\eqref{eq:Hsharp-trdet}, this is precisely~\eqref{eq:H1sharp}. Furthermore, $\mathcal H^\sharp\ge0$ and its off-diagonal entry is nonzero, so its trace is
positive; Identity~(\ref{eqLemma12}) then gives
$\tr\mathcal H^\sharp\ge6\lambda_1$. By~\eqref{eq:Hsharp-trdet}, condition~\eqref{eq:H2sharp}
holds at every point. This comparison uses only the matrix estimates. Therefore the
full conclusion of Theorem~\ref{thm:class} also holds under
\eqref{eq:osc-H1}--\eqref{eq:osc-H2}, including the endpoint
$\theta=1$. In particular, it upgrades the half-conformal
conclusion of Proposition~\ref{thm:main}.

When $\theta=0$, the comparison can also be read directly from
\[
K^\perp_{\min}\le\frac{2K^\perp_{\min}+k_2}{3}
\le\frac{K^\perp_{\min}+k_2}{2}.
\]
Requiring each of these quantities to be at least
$S^2/(24(S+3\lambda_1))$ gives successively weaker algebraic
conditions. Note that~\eqref{eq:weighted-pinching} with
$\theta=0$ implies~\eqref{eq:kmax} with $\lambda=\lambda_1$.
\end{remark}

We are ready to present the proof of Corollary \ref{cor:positive-ricci}.

\begin{proof}[{\bf Proof of Corollary \ref{cor:positive-ricci}}]
Bonnet--Myers implies that $M$ is compact and $\pi_1(M)$ is finite, and tracing the
Ricci lower bound gives $S\ge4\rho>0$. Lichnerowicz's estimate
gives $\lambda_1\ge4\rho/3$. Hence~\eqref{eq:ricci-average-pinching}
implies
\[
\frac{k_1+k_2}{2}
\ge\frac{S^2}{24(S+4\rho)}
\ge\frac{S^2}{24(S+3\lambda_1)}.
\]
Since $k_1+k_2=S/4-k_3$, this is~\eqref{eq:H1sharp} with
$\theta=0$. The same identity proves the equivalence of
\eqref{eq:ricci-kmax} and~\eqref{eq:ricci-average-pinching}.
Theorem~\ref{thm:class} therefore applies with $\theta=0$, and \eqref{eq:H2sharp} is
automatic in this case. Alternative~(iv) requires $\theta=1$ and hence
does not occur. Thus $g$ is locally conformally flat or homothetically
isometric to $\mathbb{CP}^2$ with the Fubini--Study metric. In the locally conformally flat case, Theorem~\ref{thm:class}
gives alternative~\textup{(i)} or~\textup{(ii)}. In alternative~\textup{(ii)},
however, each summand has infinite fundamental group, since it
is compact and its universal cover $\mathbb R\times\mathbb S^3$
is noncompact. By van Kampen's theorem \cite[Theorem 1.20]{Hatcher}, the fundamental group
of the connected sum is the free product of those of its
summands and is therefore infinite. This excludes
alternative~\textup{(ii)}, so $(M^4,g)$ is conformally
diffeomorphic to the round sphere $\mathbb S^4$.

Finally, suppose that $S$ is constant. In the spherical case,
$g$ is locally conformally flat and has positive Ricci curvature,
so Tani's theorem~\cite{Tani} gives constant sectional curvature
$S/12>0$. Since $M$ is simply connected, $(M^4,g)$ is
homothetically isometric to the round $\mathbb S^4$.
This completes the proof.
\end{proof}

In the Einstein case with $\mathrm{Ric}=g$, Corollary~\ref{cor:positive-ricci} applies under the
explicit bound $K_{\max}\le 5/6$; see also
\cite[Corollary~1.3(2)]{CaoTran2}. Neither of the two metrics in
the conclusion attains this value. Writing $\kappa(g)=\max_{p\in M}K_{\max}(p)$,
we now show that $\kappa$ attains its minimum outside these two models.

\begin{proposition}\label{prop:einstein-gap}
Let $\mathcal N$ be the class of closed, connected, oriented Einstein
four-manifolds with $\Ric=g$, up to isometry, excluding the round
sphere $\Sph^4$ of curvature $1/3$ and $\CP^2$ with the Fubini--Study
metric in this normalization. Then $\kappa$ attains its minimum on
$\mathcal N$, and
\[
\kappa_*:=\min_{(M,g)\in\mathcal N}\kappa(g)
\qquad\text{satisfies}\qquad \frac56<\kappa_*\le1.
\]
In particular, every closed, connected, oriented Einstein four-manifold
with $\Ric=g$ and $\kappa(g)<\kappa_*$ is isometric to one of the two
standard models.
\end{proposition}

\begin{proof}
To begin with, define $\kappa_*$ as the infimum of $\kappa(g)$ over
$\mathcal N$. Since $K^\perp=K$ for Einstein four-manifolds~\cite{ST},
Corollary~\ref{cor:positive-ricci}, applied with $S=4$ and $\rho=1$,
gives $\kappa_*\ge5/6$. Note that the product $\Sph^2(1)\times\Sph^2(1)$ belongs
to $\mathcal N$ and has $\kappa=1$. If $\kappa_*=1$, this product
therefore realizes the infimum. Otherwise, choose a minimizing sequence
$(M_j,g_j)$ in $\mathcal N$ with $\kappa(g_j)\le1$.

The Bonnet--Myers theorem gives $\operatorname{diam}(M_j,g_j)\le\pi\sqrt3$.
For any orthonormal frame
$\{e_1,e_2,e_3,e_4\}$, the Einstein equation gives
\[
K(e_1,e_2)=1-K(e_1,e_3)-K(e_1,e_4)\ge1-2\kappa(g_j)\ge-1,
\]
so the curvature tensors are uniformly bounded. As $\Ric_{g_j}>0$, Bochner's
theorem gives $b_1(M_j)=0$, where $b_i(M_j)=\dim H^i(M_j;\mathbb R)$ denotes the $i$-th Betti
number and Poincar\'e duality shows that the Euler characteristic $$\chi(M_j)=2+b_2(M_j)\ge2.$$ Now, the Chern--Gauss--Bonnet formula for Einstein metrics
(see, e.g., \cite{GurskyLeBrun}) gives
\begin{equation*}
16\pi^2\le8\pi^2\chi(M_j)=\int_{M_j}\left(|W^+|^2+|W^-|^2+\frac{S^2}{24}\right)\,dV_{g_j}
\le C\,\mathrm{Vol}(M_j,g_j),
\end{equation*}
where $C$ does not depend on $j$. Hence the volumes are bounded away from zero.

By the Cheeger--Gromov compactness theorem \cite{Petersen}, after passing to a
subsequence there are a closed manifold $M_\infty$ and diffeomorphisms
$F_j\colon M_\infty\to M_j$ such that $F_j^*g_j$ converges in $C^{1,\alpha}$ to a
metric $g_\infty$. In harmonic coordinates the equation $\Ric=g$ is elliptic,
so elliptic regularity gives smooth convergence, after adjusting the
diffeomorphisms if necessary~\cite{DeTurckKazdan}. Consequently,
$(M_\infty,g_\infty)$ is a closed, connected, orientable Einstein
manifold with $\Ric_{g_\infty}=g_\infty$. Thus the sectional curvatures
converge uniformly on the compact bundle of tangent $2$-planes over
$M_\infty$, and
\[
\kappa(g_\infty)=\lim_{j\to\infty}\kappa(g_j)=\kappa_*\ge\frac56.
\]
The round sphere and the Fubini--Study metric have $\kappa=1/3$ and
$\kappa=2/3$, respectively. Therefore, after choosing an orientation,
$(M_\infty,g_\infty)$ belongs to $\mathcal N$ and realizes the infimum.
Applying Corollary~\ref{cor:positive-ricci} to this minimizer rules out
$\kappa_*=5/6$.
\end{proof}
\begin{remark}
The product $\mathbb S^2(1)\times\mathbb S^2(1)$ shows
that the classification in Proposition~\ref{prop:einstein-gap}
fails under the bound $K_{\max}\leq1$.
It is natural to ask whether $\kappa_*=1$, or equivalently,
whether the classification holds under the strict bound
$\kappa(g)<1$. Even an affirmative answer would leave open
the classification of all minimizers.
\end{remark}

\vspace{0.20cm}
\noindent{\bf AI disclosure:} During the preparation of this paper, the authors used AI tools to refine the text, edit the figures, check the calculations, review the proofs, and organize the presentation. The authors assume full responsibility for the mathematical content.

%\vspace{0.20cm}
%\noindent{\bf Acknowledgment:} 

\end{document}